\documentclass[11pt]{amsart}
\usepackage[margin=0.75in]{geometry}
\usepackage{amsmath,mathtools,amsthm}
\usepackage{amssymb,microtype}
\usepackage[colorlinks=true,linkcolor=blue,urlcolor=blue,citecolor=blue]{hyperref}
\usepackage{booktabs,array,longtable,todonotes}

\usepackage{graphicx}
\usepackage{subcaption}

\newcommand{\C}{\mathbb{C}}
\newcommand{\D}{\mathbb{D}}
\newcommand{\T}{\mathbb{T}}

\newcommand{\R}{\mathbb{R}}
\newcommand{\Z}{\mathbb{Z}}

\newcommand{\norm}[1]{\left\lVert #1\right\rVert}

\renewcommand{\Re}{\operatorname{Re}}

\newcommand{\ph}{\operatorname{ph}}
\newcommand{\sgn}{\operatorname{sgn}}
\DeclarePairedDelimiter{\abs}{\lvert}{\rvert}

\theoremstyle{plain}
\newtheorem{theorem}{Theorem}[section]
\newtheorem{lemma}[theorem]{Lemma}
\newtheorem{conjecture}[theorem]{Conjecture}
\newtheorem{corollary}[theorem]{Corollary}
\newtheorem{proposition}[theorem]{Proposition}
\theoremstyle{definition}
\newtheorem{remark}[theorem]{Remark}
\theoremstyle{definition}
\newtheorem{definition}[theorem]{Definition}

\numberwithin{equation}{section}
\usepackage{thm-restate}
\title{A weighted $L^1$ lower bound for polynomials}
\date{December 7, 2026}

\author[G\'omez-Serrano]{Javier G\'omez-Serrano}
\address{Department of Mathematics, Brown University, Providence, Rhode Island, USA} 
\email{javier\_gomez\_serrano@brown.edu}

\author[Ortega-Cerd\`{a}]{Joaquim Ortega-Cerd\`{a}}
\address{Departament de Matem\`{a}tiques i Inform\`{a}tica, Universitat de
Barcelona, Gran Via 585, 08007 Barcelona, Spain \endgraf\indent
CRM, Centre de Recerca Matemàtica, Campus de Bellaterra Edifici C, 08193
Bellaterra, Barcelona, Spain}
\email{jortega@ub.edu}

\author[Tamura]{Zen Tamura}
\address{Department of Mathematics, Brown University,
Providence, Rhode Island, USA\endgraf\indent
Keio University, Tokyo, Japan}
\email{zen\_tamura@brown.edu, zen.tamura@keio.jp}

\begin{document}

\begin{abstract}
\normalsize
    We prove that the minimum $L^1$ norm of degree $n$ polynomials with complex coefficients of modulus at least 1 is attained by unimodular multiples of the rotated Dirichlet kernel. This answers a question of Borwein--Erd\'elyi--Ferguson--Lockhart. 
\end{abstract}

\maketitle

\section{Introduction}

In this paper we will be interested in the following conjecture of Littlewood:

\begin{conjecture}
Let $n_1<n_2<\cdots<n_N$ be integers and let $a_1,\ldots,a_N\in\C$ satisfy $|a_k|\ge 1$. Then
\begin{equation}\label{eq:littlewood}
    \norm{\sum_{k=1}^N a_k e^{in_kt}}_{L^1} \ge c\log N
\end{equation}
for some absolute constant $c>0$.    
\end{conjecture}

This was proved independently by Konyagin \cite{Konyagin1982}
and McGehee--Pigno--Smith \cite{MPS1981}. The latter proved the stronger inequality
\begin{equation}\label{eq:MPS}
    \norm{\sum_{k=1}^N a_k e^{in_kt}}_{L^1} \ge c\sum_{k=1}^N \frac{|a_k|}{k},
\end{equation}
for arbitrary $a_k \in \C$, which proves \eqref{eq:littlewood} with $c = 1/30$. Stegeman \cite{Stegeman1982} later improved the constant in \eqref{eq:littlewood} to $c = 4/\pi^3$. The Dirichlet kernel shows that \eqref{eq:littlewood} cannot hold with $c>4/\pi^2$, and it is
conjectured that $4/\pi^2$ is asymptotically the optimal constant. 

A longstanding variant  in this area is whether the minimum $L^1$ norm on the unit circle of complex polynomials of degree $n$ whose coefficients have modulus at least 1 is attained by the Dirichlet kernel $D_n(z) = 1 + z + z^2 + \cdots + z^n$, see \cite{BEFL2008}. This was known for Littlewood polynomials (when the coefficients $a_k \in \{-1, 1\}$) by a result of Kleme\v{s}~\cite{Klemes2001}, but the general case  when $|a_k| \ge 1$ has been open. We answer the conjecture affirmatively and characterize the cases where equality holds.

Let $\D = \{z \in \C: |z| < 1 \}$ denote the open unit disc and let $\T = \{z \in \C: |z| = 1 \}$ denote the unit circle. For $p \in L^1(\T)$, we use the normalized $L^1$ norm on the unit circle,
\[
\norm{p}_{L^1} = \frac{1}{2\pi} \int_0^{2\pi}|p(e^{it})| \, dt.
\]
We use the Fourier coefficient convention 
\[
\widehat{p}(k) = \frac{1}{2\pi} \int_0^{2\pi} p(e^{it}) e^{-ikt} \, dt, \qquad (k \in \Z).
\]

Our main result is the following.
\begin{theorem}\label{thm:dirichlet}
    Let $n \ge 0$ and $p(z) = \sum_{j=0}^n a_j z^j$ be a complex polynomial of degree $n$, and let $D_n(z) = \sum_{j=0}^n z^j$ be the Dirichlet kernel. If the coefficients $a_j$ satisfy $|a_j| \ge 1$ for $0 \le j \le n$, then
    \begin{equation}\label{eq:cor_main}
        \norm{p}_{L^1} \ge \norm{D_n}_{L^1},
    \end{equation}
    with equality if and only if $p(z)=e^{i\gamma}D_n(e^{i\tau}z)$ for some $\gamma,\tau\in\R$. 
    
    Consequently, for $n \ge 1$, if $|a_j| \ge 1$ and $a_0 = a_1=1$, then the Dirichlet kernel is the unique minimizer.
\end{theorem}

To prove Theorem \ref{thm:dirichlet}, we consider a more general weighted $L^1$ inequality for polynomials. For $n \ge 0$, let $R(z)$ be a nonzero palindromic polynomial with nonnegative coefficients
\begin{equation}\label{eq:R_polynomial}
    R(z) = \sum_{j=0}^n b_j z^j, \qquad b_j = b_{n-j} \ge 0. 
\end{equation}
Throughout the paper, $R(z)$ will refer to this polynomial. We define the \emph{weights} $\beta_j(R)$ associated with $R(z)$ as 
\begin{equation}\label{eq:beta_weight_def}
    \beta_j(R) = \frac{1}{2\pi} \int_0^{2\pi} e^{ijt} \frac{\overline{R(e^{it})}}{|R(e^{it})|} \, dt.
\end{equation}
The weights $\beta_j(R)$ are real, satisfy $\beta_j(R) = \beta_{n-j}(R)$, and lie in $[-1,1]$ (Lemma \ref{lem:weight_properties}). The weights $\beta_j(R)$ are also the first variation of the $L^1$ norm of $R(z)$ in the direction $z^j$ (Lemma \ref{lem:first_variation}). We have the following result.

\begin{theorem}\label{thm:main}
    Fix $n \ge 0$ and let $R(z)=\sum_{j=0}^n b_jz^j$ be a nonzero
    palindromic polynomial with nonnegative coefficients
    $b_j=b_{n-j}\ge 0$.

    The following are equivalent:
    \begin{enumerate}
        \item $\beta_j(R)\ge 0$ for $0\le j\le n$.

        \item Every complex polynomial $p(z) = \sum_{j=0}^n a_j z^j$ with $|a_j|\ge b_j$ for $0\le j\le n$ satisfies
        \[
            \norm{p}_{L^1} \ge\norm{R}_{L^1}.
        \]
    \end{enumerate}
    If either condition holds, then every complex polynomial $p(z) =\sum_{j=0}^n a_j z^j$ satisfies
    \begin{equation}\label{eq:main}
        \norm{p}_{L^1} \ge \sum_{j=0}^n\beta_j(R)|a_j|.
    \end{equation}
    Equality holds when $p=R$.
\end{theorem}

\begin{remark}
    The weighted inequality \eqref{eq:main} in Theorem \ref{thm:main} can be viewed as a finite-degree analogue of the classical Hardy--Littlewood--Fejér inequality \cite{Shields1983}. When $f \in H^1(\T)$ (the subspace of $L^1(\T)$ where Fourier coefficients of negative indices vanish),
    \[
    \norm{f}_{L^1} \ge \frac{1}{\pi} \sum_{j=0}^\infty \frac{1}{j+1} |\widehat{f}(j)|.
    \]
    The constant $1/\pi$ is sharp. This inequality is also known as Hardy's inequality in the literature (see \cite{Duren1970}). In particular, for any polynomial $p(z) = \sum_{j=0}^n a_j z^j$, this implies
    \begin{equation}\label{eq:hardy_ineq_polynomial}
        \norm{p}_{L^1} \ge \sum_{j=0}^n \frac{1}{\pi(j+1)}|a_j|.
    \end{equation}
    
    We further observe that applying \eqref{eq:hardy_ineq_polynomial} to polynomials with coefficients $|a_j|\ge1$ for $0 \le j \le n$ yields
    \[
    \norm{p}_{L^1} \ge \frac{1}{\pi} \sum_{j=0}^n \frac{1}{j+1} = \frac{1}{\pi} \log n + O(1).
    \]
    In contrast, the bound \eqref{eq:cor_main} in Theorem \ref{thm:dirichlet} implies
    \[
    \norm{p}_{L^1} \ge \norm{D_n}_{L^1} = \frac{4}{\pi^2} \log n +O(1),
    \]
    where the asymptotic expression for the $L^1$ norm of the Dirichlet kernel is a well-known result (see \cite{BloomGreen2026} for example). Compared to simply applying the classical Hardy--Littlewood--Fejér inequality, our result therefore improves the leading constant in the logarithmic lower bound by a factor of $4/\pi$.
    
\end{remark}

\subsection*{Main ideas of the proof}
 We briefly sketch the proof of  (1) $\implies$ (2) in  Theorem \ref{thm:main} for even-degree conjugate reciprocal polynomials to motivate the construction of a test function $U$ in the following sections. The full proof for conjugate reciprocal polynomials is given in Section \ref{sec:self_reciprocal_polynomials}.

Given a polynomial $p(z) = \sum_{j=0}^n a_j z^j$, write
\[
    p^*(z) = \sum_{j=0}^n \overline{a_{n-j}} z^j.
\]
If $p^*(z) = p(z)$, we say that the polynomial $p$ is
\emph{conjugate reciprocal}.

Suppose $\beta_j(R) \ge 0$ for all $0 \le j \le n$. We first use conjugate reciprocity to construct a real-valued
trigonometric polynomial that has the same $L^1$ norm as the
original polynomial $p$. For a conjugate reciprocal polynomial
$p$ of degree at most $n = 2m$, where $m \ge 1$, define
\begin{equation}\label{eq:T_def}
    T(t) = e^{-imt}p(e^{it})
    = \sum_{\ell=-m}^m a_{m+\ell}e^{i\ell t} = a_m + 2 \Re
    \sum_{k=1}^m a_{m+k}e^{ikt}.
\end{equation}
By conjugate reciprocity, $a_{m-k} = \overline{a_{m+k}}$
for $0 \le k \le m$. In particular, $a_m \in \R$,
and it follows that $T$ is real-valued.
Furthermore, the $L^1$ norm remains invariant
\begin{align}\label{eq:T_p_L1}
    \norm{p}_{L^1}
    = \frac{1}{2\pi}\int_0^{2\pi}
    |e^{-imt}p(e^{it})|\,dt
    = \frac{1}{2\pi}\int_0^{2\pi}|T(t)|\,dt = \norm{T}_{L^1}.
\end{align}

Define the \emph{phase} of a complex number $z$ as $\ph(z) = z/|z|$ for $z \ne 0$ and $\ph(0) = 0$.
To prove that condition (1) implies condition (2) in Theorem \ref{thm:main} for even-degree conjugate reciprocal polynomials, we claim that it suffices to construct a real-valued function $U$ satisfying
\begin{align}\label{eq:U_conditions}
    |U(t)| \le 1, \qquad \widehat{U}(k) = \beta_{m+k}(R)\ph(a_{m+k}), \quad (0 \le k \le m).
    \tag{$\star$}
\end{align}
To see this, assuming \eqref{eq:U_conditions} and substituting \eqref{eq:T_def}, first consider
\begin{align*}
    \frac{1}{2\pi}\int_0^{2\pi}T(t)U(t)\,dt
    &= a_m\widehat{U}(0) + 2\Re \sum_{k=1}^m a_{m+k}\overline{\widehat{U}(k)} \\
    &= |a_m|\beta_m(R) + 2\sum_{k=1}^m |a_{m+k}|\beta_{m+k}(R) \\
    &= \sum_{j=0}^{2m}\beta_j(R)|a_j|,
\end{align*}
where the last equality follows from conjugate reciprocity and the symmetry of the weights $\beta_{m+k}(R) = \beta_{m-k}(R)$.

By the bound $|U(t)| \le 1$ specified in \eqref{eq:U_conditions}, by \eqref{eq:T_p_L1}, and because $U$ and $T$ are real-valued,
\begin{equation}
    \sum_{j=0}^{2m}\beta_j(R)|a_j| = \frac{1}{2\pi}\int_0^{2\pi}T(t)U(t)\,dt \le \frac{1}{2\pi}\int_0^{2\pi}|T(t)U(t)|\,dt \le  \frac{1}{2\pi}\int_0^{2\pi}|T(t)|\,dt
    = \norm{p}_{L^1}.
\end{equation}
Combined with the assumption $|a_j| \ge b_j$ and Lemma \ref{lem:weight_sum}, this implies $\norm{p}_{L^1} \ge \norm{R}_{L^1}$. Thus, the problem for even-degree conjugate reciprocal
polynomials reduces to constructing a real-valued test function $U$ with the properties \eqref{eq:U_conditions}.

\subsection*{Organization}
We develop the ideas necessary to prove Theorem \ref{thm:main} by first constructing a bounded, real-valued test function in Section \ref{subsec:construction_bounded_test_function}. We then prove the theorem for conjugate reciprocal polynomials in Section \ref{sec:self_reciprocal_polynomials} and pass to arbitrary complex polynomials by averaging the estimates from a family of conjugate reciprocal polynomials (Section 
\ref{sec:arbitrary_complex_polynomials}). In Section \ref{sec:dirichlet_kernel}, we restrict our attention to when $R(z)$ is the Dirichlet kernel and prove Theorem \ref{thm:dirichlet}.

\subsection*{Acknowledgments}
JGS and ZT were partially supported by the National Science Foundation through grants DMS-2247537, DMS-2434314, and DMS-2554957. JOC was supported by grant PID2024-160033NB-I00 of the Agencia Estatal de Investigación and by 2025 SGR 00075 and the 2024 ICREA 00142 grant of the Generalitat de Catalunya. We wholeheartedly thank the Department of Mathematics at Brown University for hosting ZT during the development of this project.

\subsection*{AI Statement}
In late October, after several interactions, GPT-6.0 Astra first suggested a proof strategy for Theorem \ref{thm:dirichlet}. Building on this initial idea, we proved a more general statement for polynomials (Theorem \ref{thm:main}) in mid November. During this phase of the project, we used GPT-6.0 and GPT-6.2 to assist in writing some steps of the proofs. 
The authors have reorganized, substantially simplified, and rewritten any steps that were suggested by LLMs. All mathematical statements and proofs have been independently verified by the authors.

The (auto)-formalization in Lean was carried out with Claude. The project uses Lean v4.36.0 and Mathlib v4.36.0 and can be accessed at https://github.com/joaquimortega/weighted-l1-dirichlet. All the results (except Hardy's inequality mentioned in a remark) have been formalized and use only propext, Classical.choice and Quot.sound. There are trivial divergences on the choice of route of proof of several lemmas, and some of the Lean statements are stronger than those in the text. All these differences have been documented in the file NOTEBOOK.md in the GitHub repository.

\section{Weighted \texorpdfstring{$L^1$}{L1} inequalities for polynomials}
\label{sec:weighted_l1_inequalities}
In this section, we will develop the ideas necessary to prove Theorem \ref{thm:main}. We first construct a bounded real-valued test function using Carathéodory--Fejér interpolation. We then use this test function to prove the weighted inequality \eqref{eq:main} for conjugate reciprocal polynomials. We will pass to arbitrary complex polynomials by averaging the estimates.

\subsection{Construction of a bounded test function}
\label{subsec:construction_bounded_test_function}
Our goal is to construct a real-valued function $U$
satisfying \eqref{eq:U_conditions}. The main difficulty is
obtaining a uniform bound $|U(t)| \le 1$ while also requiring the condition on $\widehat{U}(k)$. To achieve this, we will first construct an analytic function $H$ on $\D$ satisfying $\abs{\Re H(z)} < 1$, and of the form
\begin{equation}\label{eq:H_desired}
    H(z) = \beta_m(R)\ph(a_m) + 2 \sum_{k=1}^m \beta_{m+k}(R) \ph(a_{m+k}) z^k + \sum_{k \ge m+1} \delta_k z^k.
\end{equation}
Here, we will assume $\beta_m(R) < 1$. The case $\beta_m(R) = 1$ is covered by Corollary \ref{cor:real_strip}.

With this function $H$, for every $r\in(0,1)$,
\[
    U_r(t) = \Re H(re^{it})
\]
is real-valued, satisfies $|U_r(t)| < 1$, and
\[
    \widehat{U}_r(k) = \beta_{m+k}(R)\ph(a_{m+k})r^k, \quad (0 \le k \le m).
\]
Thus, as $r \uparrow 1$, the Fourier coefficients of $U_r$ converge to the desired values in \eqref{eq:U_conditions}.

To construct such a function, one approach is to first construct a bounded real-valued function whose Fourier coefficients have one of the desired factors $\beta_{m+k}(R)$ as specified in \eqref{eq:U_conditions} and account for the missing phase factor $\ph(a_{m+k})$ later. A natural starting point is $R/|R|$ because by definition of the weights $\beta_j(R)$ in \eqref{eq:beta_weight_def} and by Lemma \ref{lem:weight_properties}, $\widehat{R/|R|}(j) = \overline{\beta_j(R)} = \beta_j(R)$. To obtain the desired $\beta_{m+k}(R)$, we consider the sign of the centered reference polynomial $R(z)$, defined by 
\begin{align}\label{eq:sigma_star}
    \sigma_*(t) = \sgn(e^{-imt}R(e^{it})).
\end{align}
Since $R$ is palindromic with real coefficients, $e^{-imt}R(e^{it}) = b_m + 2 \sum_{k=1}^m b_{m+k} \cos(kt)$ is real (here $n = 2m$), so  $\sigma_*$ is real-valued and satisfies $|\sigma_*(t)| \le 1$. Furthermore, $R(e^{it})/|R(e^{it})| = e^{imt}\sigma_*(t)$ almost everywhere, so by \eqref{eq:beta_weight_def},
\[
    \beta_j(R)= \frac{1}{2\pi}\int_0^{2\pi}
    e^{ijt}\frac{\overline{R(e^{it})}}{|R(e^{it})|}\,dt = \frac{1}{2\pi}\int_0^{2\pi}
    e^{i(j-m)t}\sigma_*(t)\,dt.
\]
Setting $j = m-k$ and by symmetry of the weights (Lemma \ref{lem:weight_properties}), and by assumption $\beta_j(R) \ge 0$,
\begin{equation}\label{eq:sigma_star_fourier}
    \widehat{\sigma}_*(k) = \frac{1}{2\pi}\int_0^{2\pi} e^{-ikt}\sigma_*(t)\,dt
    = \beta_{m-k}(R)
    = \beta_{m+k}(R) \ge 0,
    \qquad (0 \le k \le m).
\end{equation}
We address how to account for the missing phase factor $\ph(a_{m+k})$ in the next section.

We make one further reduction. To construct an analytic function $H$ on $\D$ with bounded real part, we first construct an analytic function $G$ on $\D$ satisfying
$|G(z)| < 1$ for $z\in\D$. We then transfer $G$ to the strip $\{w\in\C: \abs{\Re w}<1\}$ using the conformal map $w \mapsto \frac{4}{\pi}\arctan w$.

\subsubsection{Analytic bounded functions on \texorpdfstring{$\D$}{the disc}}

In this subsection, we will be working with functions in the following space.

\begin{definition}[Schur class]
    The \emph{Schur class} $\mathcal{S}$ is the class of functions
\[
\mathcal{S} = \{F:\D \to \C \text{ analytic} : |F(z)| \le 1 \text{ for } z \in \D  \}.
\]
Equivalently, if $H^{\infty}(\D)$ denotes the Banach algebra of bounded analytic functions on $\D$, then $\mathcal S$ is the closed unit ball of $H^{\infty}(\D)$ \cite{AglerMcCarthy2002}.
\end{definition}

We will use the matrix formulation of Carathéodory--Fejér interpolation. For $c=(c_0,\ldots,c_d)\in\C^{d+1}$, let
$T_d(c)$ denote the lower triangular Toeplitz matrix whose entries are given by
\[
    (T_d(c))_{ij} =
    \begin{cases}
        c_{i-j}, & i \ge j,\\
        0, & i < j,
    \end{cases}
    \qquad 0 \le i,j \le d.
\]
The classical Carathéodory--Fejér interpolation criterion is the following \cite{sarason1967, AglerMcCarthy2002}.

\begin{theorem}[Carathéodory--Fejér interpolation]
\label{thm:caratheodory_fejer}
    Given $c= (c_0, \ldots, c_d) \in \C^{d+1}$, there exists a function $F \in \mathcal S$ whose expansion around zero is given by
    \[
    F(z) = \sum_{j=0}^d c_j z^j + \sum_{j \ge d+1} \delta_j z^j,
    \]
    if and only if $\norm{T_d(c)} \le 1$, where $\norm{\cdot}$ is the operator norm in $\ell^2$.
\end{theorem}

We will use Carathéodory--Fejér interpolation to prove the following proposition. This allows us to replace finitely many initial Taylor coefficients $\phi_j$ of $G \in \mathcal{S}$ with complex numbers $c_j$ that satisfy $|c_j| \le \phi_j$. This allows us to account for the missing phase factor $\ph(a_{m+k})$.

\begin{proposition}\label{prop:removing_coeffcient}
    Suppose $G \in \mathcal{S}$, and $G$ is given by the expansion
    \[
    G(z) = \sum_{j \ge 0}\phi_jz^j,
    \]
    where $\phi_j \ge 0$ for $0 \le j \le d$. If a sequence $c = (c_0, \ldots, c_d) \in \C^{d+1}$ satisfies
    \[
    |c_j| \le \phi_j, \qquad (0 \le j \le d),
    \]
    then there exists $B(z) \in \mathcal{S}$ whose expansion is given by
    \[
    B(z) = \sum_{j=0}^d c_j z^j + \sum_{j \ge d+1} \delta_j z^j.
    \]
\end{proposition}
\begin{proof}
    Since $G \in \mathcal{S}$,  Theorem \ref{thm:caratheodory_fejer} implies
    \begin{equation}\label{eq:Tdb}
        \norm{T_d(\phi)} \le 1,
    \end{equation}
    where $\phi = (\phi_0,\ldots,\phi_d)$. For any $x = (x_0,\ldots,x_d) \in \C^{d+1}$, by the triangle inequality and the hypothesis $|c_j| \le \phi_j$, we have
    \[
        \left|(T_d(c)x)_j\right|
        = \left|\sum_{k=0}^j c_{j-k}x_k\right|
        \le \sum_{k=0}^j \phi_{j-k}|x_k|
        = (T_d(\phi)|x|)_j,
    \]
    for $0 \le j \le d$, where
    $|x| = (|x_0|,\ldots,|x_d|)$. Consequently, 
    \[
    \norm{T_d(c)x}_{\ell^2}^2 = \sum_{j=0}^d |(T_d(c)x)_j|^2 \le \sum_{j=0}^d |(T_d(\phi)|x|)_j|^2 = \norm{T_d(\phi)|x|}_{\ell^2}^2.
    \]
    After taking square roots, by definition of the operator norm and by \eqref{eq:Tdb},
   \[
    \norm{T_d(c)x}_{\ell^2} \le \norm{T_d(\phi)|x|}_{\ell^2}  \le \norm{T_d(\phi)}\norm{|x|}_{\ell^2} \le \norm{x}_{\ell^2}.
   \]
    Since this holds for every $x \in \C^{d+1}$, this implies $\norm{T_d(c)} \le 1$.

    Applying Theorem \ref{thm:caratheodory_fejer} again, there exists $B \in \mathcal{S}$ with the desired Taylor coefficients $c_0,\ldots,c_d$.
\end{proof}

\subsubsection{Analytic functions with bounded real part}
\label{subsec:bounded_real_part}
In this subsection, we use the previous section to construct an analytic function with bounded real part and desired Fourier coefficients. The goal is to construct an analytic function $H$ that satisfies $\abs{\Re H(z)}  < 1$ and is of the form \eqref{eq:H_desired}. Following Courtney--Sarason \cite{courtney_sarason}, we use a conformal map from a vertical strip to the unit disc to reduce the construction of analytic functions with bounded real part to a Carathéodory--Fejér interpolation problem. We will use the fact that $A =\{w \in \C: \abs{\Re w}<1 \}$ is conformally equivalent to $\D$ under the map $\Phi: A \to \D$ defined by
\begin{equation}\label{eq:Phi_def}
    \Phi(w) = \tan(\pi w/4).
\end{equation}

\begin{proposition}\label{prop:real_strip}
    Let $\sigma \in L^{\infty}(\T)$ be real-valued, satisfy $\norm{\sigma}_{L^\infty} \le 1$, and
    \[
    0 \le \widehat{\sigma}(0) <1, \quad \widehat{\sigma}(k) \ge 0 \, \qquad  (1 \le k \le d).
    \]
    If $\mu \in \R$, $q_1 ,\ldots, q_d \in \C$ satisfy $|\mu| \le \widehat{\sigma}(0)$ and $|q_k| \le \widehat{\sigma}(k)$, then there exists an analytic function $H$ on $\D$ of the form 
    \[
    H(z) = \mu + 2 \sum_{k=1}^d q_k z^k + \sum_{k \ge d+1} \delta_k z^k,
    \]
    that satisfies $\abs{\Re H(z)}< 1$.
\end{proposition}
We will prove Proposition \ref{prop:real_strip} using Proposition \ref{prop:removing_coeffcient}. To do this, we first construct a function $G$ that satisfies the hypotheses of Proposition \ref{prop:removing_coeffcient}.

\begin{lemma}\label{lem:construct_G}
    Let $\sigma, \mu, q_1, \ldots, q_d$ satisfy the hypotheses of Proposition \ref{prop:real_strip}. Define
    \begin{equation}\label{eq:H_star_G}
\begin{aligned}
    H_*(z) &= \widehat{\sigma}(0)
    + 2\sum_{k\ge 1}\widehat{\sigma}(k)z^k,
    &\qquad
    G(z) &= \Phi(H_*(z))
    = \tan\bigg(\frac{\pi H_*(z)}{4}\bigg), \\
    h(z) &= \mu + 2\sum_{k=1}^d q_k z^k
    := \sum_{j=0}^d \gamma_j z^j,
    &\qquad
    b(z) &= \Phi(h(z))
    = \tan\bigg(\frac{\pi h(z)}{4}\bigg),
\end{aligned}
\end{equation}
    where $G(z) $ is defined on $\D$ and $b(z)$ is defined for $z$ sufficiently close to 0.
    Then,
    \begin{enumerate}
    \item $H_*(z)$ is analytic on $\D$,
        \item $ \abs{\Re H_*(z)}< 1$ for $z \in \D$,
        \item $b(z)$ is analytic near 0,
        \item $G(z) \in \mathcal S$.
    \end{enumerate}

\end{lemma}
\begin{proof}
\textbf{(1)}. Since $\norm{\sigma}_{L^\infty} \le 1$, $|\widehat{\sigma}(k)| \le 1$ for every $k \in \Z$.  In each term of the power series defining $H_*(z)$ in \eqref{eq:H_star_G}, this implies $|2 \widehat{\sigma}(k)z^k| \le 2 |z^k|$. Therefore, the series
    \[
    2\sum_{k=1}^\infty|\widehat{\sigma}(k)z^k| \le 2 \sum_{k=1}^\infty |z^k| = \frac{2|z|}{1-|z|}
    \]
    converges for $z \in \D$. This implies that the series defining $H_*$ converges absolutely for $z \in \D$, and thus $H_*$ is analytic on $\D$.
    
    \textbf{(2)}. $\sigma$ is a real-valued function by hypothesis, so $\widehat{\sigma}(-k) = \overline{\widehat{\sigma}(k)}$. On one hand, we can write
    \begin{equation}\label{eq:real_part_H_star}
        \Re H_*(re^{i\theta}) = \widehat{\sigma}(0) + 2 \Re \sum_{k \ge 1} \widehat{\sigma}(k) r^ke^{ik\theta} = \sum_{k \in \Z} \widehat{\sigma}(k) r^{|k|}e^{ik\theta}.
    \end{equation}
    Using the Poisson kernel $P_r(t) = (1-r^2)/(1-2r\cos t + r^2) = \sum_{k \in \Z} r^{|k|}e^{ikt}$ and \eqref{eq:real_part_H_star}, and interchanging the sum and the integral by uniform convergence (since $\sum_{k \in \Z} r^{|k|} < \infty$), we obtain
    \[
    (P_r * \sigma)(\theta) = \frac{1}{2\pi } \int_0^{2\pi} \bigg(\sum_{k\in\Z}r^{|k|}e^{ik(\theta - t)} \bigg) \sigma(t) \, dt
        = \sum_{k \in \Z} r^{|k|}e^{ik\theta} \bigg(\frac{1}{2\pi} \int_0^{2\pi} \sigma(t) e^{-ikt} \, dt \bigg) 
        = \Re H_*(re^{i\theta}).
    \]
    By positivity of the Poisson kernel,
    \[
    \abs{\Re H_*(re^{i\theta}) }\le \frac{1}{2\pi} \int_0^{2\pi} P_r(\theta -t)|\sigma(t)| \, dt \le \frac{1}{2\pi} \int_0^{2\pi} P_r(\theta -t )\, dt = 1.
    \]
    
    To obtain the strict bound $\abs{\Re H_*} <1$, suppose $\Re H_*(re^{i\theta}) =1$ for some $r \in (0,1)$ and $\theta \in \R$. Since $P_r(\theta -t) > 0$, this would imply $\sigma(t) = 1$ almost everywhere, contradicting the hypothesis $\widehat{\sigma}(0) < 1$.  Similarly, $\Re H_* (re^{i\theta})= -1$ would force $\sigma(t) = -1$ almost everywhere, contradicting $\widehat{\sigma}(0) \ge 0$, so we conclude $ \abs{\Re H_* (z)}<1$ for $z \in \D$.

    \textbf{(3)}. By hypothesis, $h(0) =\mu \in (-1,1)$, and since $h$ is continuous at 0, $\abs{\Re h(z)} <1$ for all $z $ sufficiently close to 0. The map $\Phi$ is analytic on the strip $A = \{z \in \C: \abs{\Re z} <1 \}$, and therefore, $b  = \Phi (h(z))$ is analytic near 0.

    \textbf{(4)}. $H_*$ is analytic on $\D$ and $\Phi$ is analytic on the strip $A$, so the composition $G = \Phi \circ H_*$ is analytic on $\D$. Furthermore, by claim (2),  $H_*(z) \in A$ for $z \in \D$. $A$ and $\D$ are conformally equivalent under the map $\Phi$, so  $|G(z)| <1$ and we conclude $G \in \mathcal S$.
    \end{proof}

\begin{lemma}\label{lem:construct_G_2}
    For $G(z), b(z), H_*(z), h(z)$ defined in \eqref{eq:H_star_G}, suppose that their expansions near 0 are given by 
    \[
    G(z) = \tan \left(\frac{\pi H_*(z)}{4} \right) =\sum_{k\ge 0} \alpha_k z^k, \qquad b(z) = \tan \left(\frac{\pi h(z)}{4}\right)= \sum_{k \ge 0} \eta_k z^k.
    \]
    Then,
    \[
     \alpha_k \ge 0, \qquad |\eta_k| \le \alpha_k, \quad (0 \le k \le d).
    \]
\end{lemma}
\begin{proof}
    We will first prove that the modulus of the coefficients of $h(z)$ is dominated by the coefficients of $H_*(z)$ and use the Taylor expansion of $\tan$ to prove the desired result.
    
    Recall the Taylor expansion of $\tan$ near 0, 
    \begin{equation}\label{eq:tan_taylor_expansion}
        \tan u = u + \frac{u^3}{3} + \frac{2u^5}{15}  + \cdots  = \sum_{p \ge 1}t_p u^p, \quad t_p \ge 0,
    \end{equation}
    which converges for $|u| < \pi/2$. Since $|H_*(0)|=\widehat{\sigma}(0)<1$ and $|h(0)|=|\mu|<1$, 
    \[
    \left|\frac{\pi H_*(0)}{4} \right| < \frac{\pi}{4} < \frac{\pi }{2}, \qquad \left| \frac{\pi h(0)}{4}\right| < \frac{\pi}{4} < \frac{\pi}{2}.
    \]
    By continuity,  there exist $r_0 \in (0,1)$ and $s \in ( \pi /4, \pi/2)$ such that
    \[
    \left|\frac{\pi H_*(z)}4\right|\le s, \qquad \left|\frac{\pi h(z)}4\right|\le s,
    \qquad |z|\le r_0.
    \]
    Since $\sum_{p\ge1}t_ps^p<\infty$, the two series
    \[
    \sum_{p \ge 1} t_p \left(\frac{\pi H_*(z)}{4} \right)^p, \qquad \sum_{p \ge 1} t_p \left(\frac{\pi h(z)}{4} \right)^p,
    \]
    converge absolutely and uniformly on $|z| \le r_0$. Therefore, by Cauchy's integral formula, we can compute the Taylor coefficients $\alpha_k$ and $\eta_k$ term by term.
    
    Furthermore, because $\widehat{\sigma}(k) \ge0$ for $0\le k \le d$ by hypothesis, the first $d+1$ coefficients of  $H_*(z)$ are nonnegative. Since the Taylor coefficients $t_p$ of $\tan$ in \eqref{eq:tan_taylor_expansion} are also nonnegative, $\alpha_k \ge 0$ for $0 \le k \le d$, as desired.
    
    Using \eqref{eq:tan_taylor_expansion}, write the expansions
    \begin{equation}\label{eq:G_b_taylor_expansion}
         G(z) = \sum_{k \ge 0} \alpha_k z^k = \sum_{p \ge 1}t_p \bigg(\frac{\pi}{4}\bigg)^p (H_*(z))^p, \qquad b(z) = \sum_{k \ge 0} \eta_k z^k = \sum_{p \ge 1} t_p \bigg(\frac{\pi}{4} \bigg)^p (h(z))^p.
    \end{equation}
    Recall the notation $h(z) = \sum_{j=0}^d \gamma_j z^j $ in \eqref{eq:H_star_G}. The coefficients of $z^k$ in $(h(z))^p$ can be written as 
    \[
    \sum_{\substack{j_1 + \cdots +j_p = k \\ 0 \le j_\ell \le d}} \bigg(\prod_{\ell =1}^p \gamma_{j_\ell}\bigg),
    \]
    and by the triangle inequality,
    \begin{equation}\label{eq:coeff_hz_p}
        \left|\sum_{\substack{j_1 + \cdots +j_p = k \\ 0 \le j_\ell \le d}} \left(\prod_{\ell =1}^p \gamma_{j_\ell}\right)\right| \le \sum_{\substack{j_1 + \cdots +j_p = k \\ 0 \le j_\ell \le d}}  \bigg( \prod_{\ell = 1}^p |\gamma_{j_\ell}|\bigg).
    \end{equation}
    By hypothesis, $|\mu| \le \widehat{\sigma}(0)$ and $|q_k| \le \widehat{\sigma}(k)$ so comparing the coefficients of $h(z)$ and $H_*(z)$, $|\gamma_{k}|$  is dominated by the corresponding coefficients of $H_*(z)$:
    \[
    |\gamma_0| \le \widehat{\sigma}(0), \qquad |\gamma_k| \le 2 \widehat{\sigma}(k), \quad (1 \le k \le d).
    \]
    Combined with \eqref{eq:coeff_hz_p}, this implies that the modulus of the coefficients of $z^k$ in $h(z)^p$ is dominated by the corresponding coefficients of $z^k$ in $H_*(z)^p$, for $0 \le k \le d$. By \eqref{eq:tan_taylor_expansion}, the Taylor series of $\tan$ near 0 has nonnegative coefficients, so by \eqref{eq:G_b_taylor_expansion}, this implies 
    \begin{equation}\label{eq:condition_b_G}
        |\eta_k| \le \alpha_k, \quad (0 \le k \le d).
    \end{equation}
\end{proof}

By Lemmas \ref{lem:construct_G} and \ref{lem:construct_G_2}, $G$ defined in \eqref{eq:H_star_G} satisfies $G \in \mathcal S$, and the first $d+1$ Taylor coefficients are nonnegative. $G$ therefore satisfies the hypotheses of Proposition \ref{prop:removing_coeffcient}. We can now prove Proposition \ref{prop:real_strip}.
\begin{proof}[Proof of Proposition \ref{prop:real_strip}] 
    Let $G(z), b(z)$ be as defined in \eqref{eq:H_star_G}.
    Applying Proposition \ref{prop:removing_coeffcient} to $G(z)$, and by Lemma \ref{lem:construct_G_2}, there exists an analytic function $B(z) \in \mathcal S$ whose first $d+1$ coefficients agree with $b(z)$. Furthermore, since $|\mu| \le \widehat{\sigma}(0) < 1$ by the hypothesis, and because $\tan$ is strictly increasing on $(-\pi/2, \pi/2)$, we have
    \[
    B(0) = b(0) = \tan \left(\frac{\pi \mu}{4} \right) \in (-1,1).
    \]

    We claim $|B(z)| < 1$ for $z \in \D$. Suppose not. Since $B(z) \in \mathcal{S}$, this would imply there exists $w \in \D$ such that $|B(w)| = 1$, and $|B(z)|$ attains its maximum at $w \in \D$. However, by the maximum modulus principle, $B(z) \equiv B(w)$ would be a constant function, and in particular, $|B(0)| = |B(w)|=1$. This contradicts $B(0) \in (-1,1)$.
    
    Define 
    \[
    H(z) = \Phi^{-1}(B(z)) = \frac{4}{\pi} \arctan B(z).
    \]
    To conclude, we must verify that $\abs{\Re H} <1$ and the coefficients of $H$ are as desired. The first point follows immediately because $\Phi^{-1}$ maps $\D$ to the strip $A = \{w \in \C : \abs{\Re w} <1 \}$.
    
    For the second point, by Lemma \ref{lem:composition_analytic} (note that $\arctan$ is analytic at $B(0) = b(0) \in (-1,1)$), the compositions $\arctan \circ B$ and $\arctan \circ b$ share the first $d+1$ Taylor coefficients. This implies that we can write
    \[
    \arctan(B(z)) - \arctan(b(z)) = \sum_{j \ge d+1} \delta_j z^j.
    \]
     Since $h(z) \in A$ for $z$ sufficiently close to 0 by Lemma \ref{lem:construct_G}~(3), we have $\frac{4}{\pi}\arctan b(z) = \Phi^{-1}(\Phi(h(z))) = h(z)$ near 0. Therefore, after relabeling the coefficients $\delta_j$ to account for a factor of $4/\pi$,
    \[
    H(z) = \frac{4}{\pi}\arctan B(z) = \frac{4}{\pi} \arctan b(z) + \sum_{j \ge d+1} \tilde{\delta}_j z^j= h(z) + \sum_{j \ge d+1} \tilde{\delta}_j z^j = \mu + 2 \sum_{k=1}^d q_k z^k + \sum_{j \ge d+1} \tilde{\delta}_j z^j,
    \]
    as desired.  
\end{proof}

We have the following corollary of  Proposition \ref{prop:real_strip}, which we will use in the next section.
\begin{corollary}\label{cor:real_strip}
Let $\sigma \in L^{\infty}(\T)$ be real-valued, satisfy $\norm{\sigma}_{L^\infty} \le 1$, and suppose that
\[
0 \le \widehat{\sigma}(0) \le 1, \qquad \widehat{\sigma}(k) \ge 0, \quad (1 \le k \le d).
\]
Then every real trigonometric polynomial $T$ of the form
    \begin{equation}\label{eq:trig_poly_T}
        T(t) = \xi_0 + 2\Re \sum_{k=1}^d \xi_k e^{ikt},
    \end{equation}
    satisfies
    \[
    \norm{T}_{L^1} \ge \widehat{\sigma}(0)|\xi_0| + 2\sum_{k =1}^d \widehat{\sigma}(k) |\xi_k|.
    \]
\end{corollary}
\begin{proof}
First, suppose $\widehat{\sigma}(0) = 1$. Since $\norm{\sigma}_{L^\infty} \le 1$, for $k \ne 0$,
\[
|\widehat{\sigma}(k)| = \left|\frac{1}{2\pi} \int_0^{2\pi} (\sigma(t) - 1)e^{-ikt} \, dt \right| \le \frac{1}{2\pi} \int_0^{2\pi} (1-\sigma(t)) \, dt = 1-\widehat{\sigma}(0) = 0.
\]
Therefore, the desired inequality reduces  to $|\xi_0| \le \norm{T}_{L^1}$, which holds because
\[
|\xi_0| = \left|\frac{1}{2\pi} \int_0^{2\pi} T(t) \, dt \right| \le \norm{T}_{L^1}.
\]

    We may therefore assume $0 \le \widehat{\sigma}(0)<1$. Define
    \begin{equation}\label{eq:mu_qk_choice}
        \mu = \widehat{\sigma}(0) \ph(\xi_0) \in \R, \qquad q_k = \widehat{\sigma}(k) \ph(\xi_k) \quad (1 \le k \le d).
    \end{equation}
    By definition, $|\mu| \le \widehat{\sigma}(0)$ and $|q_k| \le \widehat{\sigma}(k)$ for $1 \le k \le d$. By Proposition \ref{prop:real_strip}, there exists an analytic function $H$ on $\D$ that satisfies
    \begin{equation}\label{eq:cor_real_strip_H}
        H(z) = \mu + 2 \sum_{k=1}^d q_k z^k + \sum_{k \ge d+1} \delta_k z^k, \qquad \abs{\Re H(z)} < 1.
    \end{equation}
    
    For $r \in (0,1)$, define
    \[
    U_r(t) = \Re H(re^{it}).
    \]
    Expanding the definitions using \eqref{eq:cor_real_strip_H},
    \begin{equation}\label{eq:U_r_expand}
        U_r(t) = \mu + 2 \Re \sum_{k=1}^d q_k r^k e^{ikt} + \Re \sum_{k \ge d+1}\delta_k r^k e^{ikt}  = \mu  + \sum_{k=1}^d(q_k r^k e^{ikt} + \overline{q_k}r^k e^{-ikt}) + \Re \sum_{k \ge d+1} \delta_k r^k e^{ikt}.
    \end{equation}

    Next consider the $L^1$ norm of $T$. By \eqref{eq:cor_real_strip_H}, $|U_r(t)| < 1$, and since both $T$ and $U_r$ are real-valued, we have
    \begin{equation}\label{eq:cor_real_strip_T_L1}
        \norm{T}_{L^1} \ge \frac{1}{2\pi}\int_0^{2\pi} |T(t) U_r(t)| \, dt \ge \frac{1}{2\pi} \int_0^{2\pi} T(t) U_r(t) \, dt.
    \end{equation}
    We will compute the last integral. Substituting \eqref{eq:trig_poly_T} and \eqref{eq:U_r_expand}, 
\[
\begin{aligned}
\frac{1}{2\pi}\int_0^{2\pi} T(t)U_r(t)\,dt &= \frac{1}{2\pi}\int_0^{2\pi}
\left(\xi_0+\sum_{k=1}^d
(\xi_k e^{ikt}+\overline{\xi_k}e^{-ikt})\right)\\
&\qquad\quad \cdot
\left(\mu+\sum_{j=1}^d
(q_jr^je^{ijt}+\overline{q_j}r^je^{-ijt})
+\operatorname{Re}\sum_{k\ge d+1}
\delta_kr^ke^{ikt}\right)\,dt.
\end{aligned}
\]
    By orthogonality, the terms with $\xi_0 \sum_{j=1}^d (q_j r^j e^{ijt} + \overline{q_j}r^j e^{-ijt})$ and $\mu \sum_{k=1}^d (\xi_k e^{ikt} + \overline{\xi_k}e^{-ikt})$ vanish because there are only positive or negative frequencies. For the term $ \sum_{k=1}^d (\xi_k e^{ikt} + \overline{\xi_k}e^{-ikt})\sum_{j=1}^d (q_j r^j e^{ijt} + \overline{q_j}r^j e^{-ijt}) $, only the terms $\xi_k \overline{q_k}r^k + \overline{\xi_k} q_k r^k$ do not vanish. 
    Furthermore, for fixed $r \in (0,1)$, the Taylor series of $H(z)$ converges uniformly on $|z| =r$ so the series $\sum_{k \ge d+1} \delta_k r^k e^{ikt}$ converges uniformly in $t$, and therefore we can integrate term by term. Since $T$ only contains frequencies between $-d$ and $d$, all terms involving $\operatorname{Re}\sum_{k \ge d+1} \delta_k r^k e^{ikt} $ vanish upon integration by orthogonality. Therefore,
    \begin{equation}\label{eq:T_Ur_integral}
        \frac{1}{2\pi}\int_0^{2\pi} T(t) U_r(t) dt = \xi_0 \mu + \sum_{k=1}^d (\xi_k \overline{q_k} + \overline{\xi_k}q_k)r^k = \xi_0 \mu + 2\sum_{k=1}^d \operatorname{Re}(\xi_k \overline{q_k})r^k = \widehat{\sigma}(0)|\xi_0| + 2\sum_{k=1}^d \widehat{\sigma}(k) |\xi_k|r^k,
    \end{equation}
    where the last equality follows from \eqref{eq:mu_qk_choice}. This holds for every $r \in (0,1)$, so letting $r \uparrow 1$, and by \eqref{eq:cor_real_strip_T_L1}, we conclude
    \[
    \norm{T}_{L^1}  \ge \lim_{r\uparrow1}\frac{1}{2\pi} \int_0^{2\pi}T(t)U_r(t)\,dt = \widehat{\sigma}(0)|\xi_0| +2\sum_{k=1}^d\widehat{\sigma}(k)|\xi_k|.
    \]
\end{proof}

\subsection{Conjugate reciprocal polynomials}
\label{sec:self_reciprocal_polynomials}

In this section, we prove the weighted inequality in
Theorem \ref{thm:main} for conjugate reciprocal polynomials.
We will split between even and odd-degree cases in the proof.

\begin{proposition}\label{prop:conjugate_reciprocal_both_degrees}
    Let
    \[
        R(z)=\sum_{j=0}^n b_jz^j, \qquad b_j=b_{n-j}\ge 0,
    \]
    be a nonzero  polynomial satisfying $\beta_j(R)\ge 0$ for $0\le j\le n$.
    If $p(z)=\sum_{j=0}^n a_jz^j$ is conjugate reciprocal,
    then
    \[
        \norm{p}_{L^1} \ge
        \sum_{j=0}^n \beta_j(R)|a_j|.
    \]
\end{proposition}

\begin{proof}
    The case $n=0$ is immediate, so assume $n\ge 1$.

    \medskip
    \noindent\textbf{Even case.}
    Suppose $n=2m$. Recall from \eqref{eq:T_def} and \eqref{eq:T_p_L1} that
    \[
        T(t)=e^{-imt}p(e^{it})
        =a_m+2 \Re 
        \sum_{k=1}^m a_{m+k}e^{ikt}
    \]
    is real-valued and satisfies $\norm{T}_{L^1} =\norm{p}_{L^1}$.  Recall also from \eqref{eq:sigma_star}  and \eqref{eq:sigma_star_fourier} the function $\sigma_*$ and its Fourier coefficients
    \[
        \sigma_*(t) =\sgn (e^{-imt}R(e^{it})), \qquad \widehat{\sigma}_*(k)=\beta_{m+k}(R) \ge 0,
        \qquad (0\le k\le m).
    \]

Applying Corollary \ref{cor:real_strip} to $T$ and $\sigma_*$, we obtain
\begin{equation}\label{eq:conjugate_reciprocal_even}
    \norm{p}_{L^1} = \norm{T}_{L^1} \ge \widehat{\sigma}_*(0)|a_m| +2\sum_{k=1}^m
        \widehat{\sigma}_*(k)|a_{m+k}|=\beta_m(R)|a_m| +2\sum_{k=1}^m \beta_{m+k}(R)|a_{m+k}| =\sum_{j=0}^{2m}\beta_j(R)|a_j|,
\end{equation}
where the last equality follows from conjugate reciprocity and the symmetry $\beta_{m-k}(R) = \beta_{m+k}(R)$.

    \medskip
    \noindent\textbf{Odd case.}
    Suppose $n=2m+1$. Unlike the even case, the centered
    polynomial $e^{-int/2}p(e^{it})$ has half-integer
    frequencies. To obtain integer frequencies, we instead
    define
    \begin{equation}\label{eq:prop_conjugate_recipricoal_T_def}
        V(t)=e^{-int}p(e^{2it})
        =\sum_{j=0}^n a_je^{i(2j-n)t}.
    \end{equation}
    By conjugate reciprocity,
    \[
        \overline{V(t)}
        =\sum_{j=0}^n a_{n-j}e^{-i(2j-n)t}
        =\sum_{j=0}^n a_je^{i(2j-n)t}
        =V(t),
    \]
    so $V$ is real-valued. Furthermore, by a change of
    variables and periodicity,
    \begin{equation}\label{eq:prop_conjugate_reciprocal_T_L1}
        \norm{V}_{L^1} = \frac{1}{2\pi}\int_0^{2\pi}|p(e^{2it})|\,dt =\frac{1}{4\pi}\int_0^{4\pi}|p(e^{iu})|\,du =\norm{p}_{L^1}.
    \end{equation}

    Define
    \begin{equation}\label{eq:sigma_n}
        \sigma_n(t) =e^{-int} \frac{R(e^{2it})}{|R(e^{2it})|} = \sgn (e^{-int}R(e^{2it})).
    \end{equation}
    Since $R$ is conjugate reciprocal, $\sigma_n$ is real-valued and satisfies $|\sigma_n(t)|\le 1$.

    By definition of $\beta_j(R)$, after the change of variables $t \mapsto 2t$ and by periodicity (as in \eqref{eq:prop_conjugate_reciprocal_T_L1}),
    \[
    \beta_j(R) =\frac{1}{2\pi}\int_0^{2\pi} e^{2ijt}
        \frac{\overline{R(e^{2it})}}{|R(e^{2it})|}\,dt =\frac{1}{2\pi}\int_0^{2\pi}
        e^{i(2j-n)t}\sigma_n(t)\,dt =\widehat{\sigma}_n(n-2j).
    \]
    By symmetry of $\beta_j(R)$,
    \begin{equation}\label{eq:beta_j_sigma_n}
        \beta_{n-j}(R) =\beta_j(R)= \widehat{\sigma}_n(2j-n), \qquad 0\le j\le n.
    \end{equation}
    Moreover, since $n$ is odd, 
    \begin{equation}\label{eq:sigm_n_translation}
        \sigma_n(t+\pi)=-\sigma_n(t).
    \end{equation}
    We claim $\widehat{\sigma}_n(k) = 0$ when $k$ is even. Computing $\widehat{\sigma}_n(k)$, and using \eqref{eq:sigm_n_translation},
    \begin{align*}
         \widehat{\sigma}_n(k) &= \frac{1}{2\pi} \int_0^{\pi} \sigma_n(t) e^{-ikt} \, dt + \frac{1}{2 \pi} \int_\pi^{2\pi} \sigma_n(t) e^{-ikt} \, dt \\
         &=  \frac{1}{2\pi} \int_0^{\pi} \sigma_n(t) e^{-ikt} \, dt + \frac{1}{2\pi} \int_0^\pi \sigma_n(s+\pi) e^{-ik(s+\pi)} \, ds \\
         &= \frac{1}{2\pi} \int_0^{\pi} \sigma_n(t) e^{-ikt} \, dt + \frac{-(-1)^k}{2\pi} \int_0^\pi \sigma_n(s) e^{-iks} \, ds,
    \end{align*}
    which equals 0 when $k$ is even.
    Consequently, by substituting $k=2j-n$ in \eqref{eq:beta_j_sigma_n},
    \begin{equation}\label{eq:sigma_n_fourier}
        \widehat{\sigma}_n(k)=
        \begin{cases}
            \beta_{(n+k)/2}(R), & k\text{ odd},\\
            0, & k\text{ even},
        \end{cases}
        \qquad 0\le k\le n.
    \end{equation}
    In particular, $\widehat{\sigma}_n(0)=0$ and $\widehat{\sigma}_n(k)\ge 0$ for $1\le k\le n$, so $\sigma_n$ satisfies the hypotheses of Corollary \ref{cor:real_strip}.  Since $V$ is real-valued and has only odd frequencies,
    we can write
    \[
        V(t)=2\Re \sum_{\ell=0}^m a_{m+\ell+1}e^{i(2\ell+1)t}.
    \]
    Applying Corollary \ref{cor:real_strip} to $V$
    and $\sigma_n$, we obtain
    \begin{equation}\label{eq:conjugate_reciprocal_odd}
        \norm{p}_{L^1} = \norm{V}_{L^1} \ge 2\sum_{\ell=0}^m
        \widehat{\sigma}_n(2\ell+1) |a_{m+\ell+1}| =2\sum_{\ell=0}^m
        \beta_{m+\ell+1}(R)|a_{m+\ell+1}| =\sum_{j=0}^{2m+1}\beta_j(R)|a_j|.
    \end{equation}
    This concludes the proof for both even and odd degrees.
\end{proof}

\subsection{Arbitrary complex polynomials}
\label{sec:arbitrary_complex_polynomials}
To pass from conjugate reciprocal polynomials to arbitrary complex polynomials, we construct a family of conjugate reciprocal polynomials $Q_\theta$ and average the estimates.

For $\theta \in [0,2\pi]$, define
\begin{equation}\label{eq:Q_theta_def}
    Q_\theta(z) = \frac{1}{2} \bigg(e^{-i\theta/2} p(z) + e^{i\theta / 2} p^*(z) \bigg).
\end{equation}
By construction, $Q_\theta^* = Q_\theta$.

\begin{lemma}\label{lem:Q_theta}
We have the following identity.
    \[
    \frac{1}{2\pi}\int_0^{2\pi} \norm{Q_\theta}_{L^1} \, d\theta = \frac{2}{\pi} \bigg( \frac{1}{2\pi} \int_0^{2\pi} |p(e^{it})| \, dt \bigg) = \frac{2}{\pi}\norm{p}_{L^1}.
    \]
\end{lemma}
\begin{proof}
    First we expand the definitions for $|Q_\theta(e^{it})|$. On $\T$, $p^*(e^{it}) = e^{int} \overline{p(e^{it})}$, so multiplying $Q_\theta(e^{it})$ by $e^{-int/2}$,
    \[
    e^{-int/2}Q_\theta(e^{it}) = \frac{1}{2}\bigg( e^{-i\theta/2}e^{-int/2} p(e^{it})  + e^{i\theta/2} e^{int/2}\overline{p(e^{it})} \bigg) = \Re (e^{-i \theta/2}e^{-int/2}p(e^{it})). 
    \]
    Therefore, with $|e^{-int/2}|=1$,
    \[
    |Q_\theta(e^{it})| = \abs{\Re  (e^{-i\theta/2} e^{-int/2}p(e^{it}))}.
    \]
    Fix $t$. In polar coordinates, we can write $e^{-int/2}p(e^{it}) = |p(e^{it})|e^{i\alpha}$, where $\alpha = \arg (e^{-int/2}p(e^{it}))$. Then,
    \[
    |Q_\theta(e^{it})| = \abs{\Re(e^{i(\alpha - \theta/2)}|p(e^{it})|)} = |p(e^{it})||\cos(\alpha - \theta/2)|.
    \]
    Therefore, integrating over $\theta$,
    \[
    \frac{1}{2\pi} \int_0^{2\pi} |Q_\theta (e^{it})| \, d\theta = \frac{|p(e^{it})|}{2\pi} \int_0^{2\pi} |\cos (\alpha - \theta/2)| \, d\theta =  \frac{2}{\pi} |p(e^{it})|.
    \]
    Finally, integrating over $t$ and by Fubini's theorem (the function $(\theta,t)\mapsto|Q_\theta(e^{it})|$ is continuous on $[0,2\pi]^2$; in particular, $\theta\mapsto\norm{Q_\theta}_{L^1}$ is continuous), we conclude
    \[
     \frac{1}{2\pi}\int_0^{2\pi} \norm{Q_\theta}_{L^1} \, d\theta =\frac{1}{2\pi}\int_0^{2\pi} \bigg (\frac{1}{2\pi} \int_0^{2\pi}|Q_\theta(e^{it})| \, d\theta \bigg) \, dt  = \frac{2}{\pi} \norm{p}_{L^1}.
    \]
\end{proof}

We now establish the weighted inequality for arbitrary
complex polynomials.

\begin{proposition}\label{prop:arbitrary_complex}
Let $p(z) = \sum_{j=0}^n a_j z^j$ be a complex polynomial. 
   If $\beta_j(R)\ge 0$ for $0\le j\le n$,
    then 
    \[
        \norm{p}_{L^1}
        \ge\sum_{j=0}^n\beta_j(R)|a_j|.
    \]
\end{proposition}

\begin{proof}
    By definition of $Q_\theta$ in  \eqref{eq:Q_theta_def}, $Q_\theta$ reads as
    \[
        Q_\theta(z)
        =\frac{1}{2}\sum_{j=0}^n
        \left(e^{-i\theta/2}a_j
        +e^{i\theta/2}\overline{a_{n-j}}\right)z^j.
    \]
    The modulus of the coefficient of $z^j$
    in $Q_\theta$ is
    \[
    \left|\frac{1}{2} \left(e^{-i\theta/2}a_j + e^{i\theta/2} \overline{a_{n-j}} \right) \right| = \left| \frac{e^{-i\theta/2}}{2} (a_j + e^{i\theta }\overline{a_{n-j}})\right| = \frac{1}{2}\left| a_j + e^{i\theta}\overline{a_{n-j}} \right|.
    \]
    By Lemma \ref{lem:average_modulus},
    \[
        \frac{1}{2\pi}\int_0^{2\pi}
        \left|
        \frac{a_j+e^{i\theta}\overline{a_{n-j}}}{2}
        \right|\,d\theta
        \ge\frac{1}{\pi}(|a_j|+|a_{n-j}|).
    \]
    Multiplying by $\beta_j(R)\ge 0$, summing over $j$,
    and using the symmetry $\beta_j(R) = \beta_{n-j}(R)$,
    \begin{equation}\label{eq:beta_sum_estimate}
        \begin{aligned}
            \frac{1}{2\pi}\int_0^{2\pi}
        \sum_{j=0}^n\beta_j(R)
        \left|
        \frac{a_j+e^{i\theta}\overline{a_{n-j}}}{2}
        \right|\,d\theta &\ge
        \frac{1}{\pi}\sum_{j=0}^n
        \beta_j(R)(|a_j|+|a_{n-j}|)\\
        &=
        \frac{1}{\pi}\left(
        \sum_{j=0}^n\beta_j(R)|a_j|
        +\sum_{k=0}^n\beta_{n-k}(R)|a_k|
        \right)\\
        &=
        \frac{2}{\pi}\sum_{j=0}^n\beta_j(R)|a_j|.
        \end{aligned}
    \end{equation}
    Since $Q_\theta$ is conjugate reciprocal,
    Proposition \ref{prop:conjugate_reciprocal_both_degrees}
    implies
    \[
        \norm{Q_\theta}_{L^1}
        \ge\sum_{j=0}^n\beta_j(R)
        \left|
        \frac{a_j+e^{i\theta}\overline{a_{n-j}}}{2}
        \right|.
    \]
    Integrating over $\theta$ (both sides are continuous in $\theta$; see the proof of Lemma \ref{lem:Q_theta}) and using \eqref{eq:beta_sum_estimate},
    \begin{equation}\label{eq:Q_ineq}
        \frac{1}{2\pi}\int_0^{2\pi}
        \norm{Q_\theta}_{L^1} \,d\theta \ge
        \frac{1}{2\pi}\int_0^{2\pi}
        \sum_{j=0}^n\beta_j(R)
        \left|
        \frac{a_j+e^{i\theta}\overline{a_{n-j}}}{2}
        \right|\,d\theta \ge
        \frac{2}{\pi}\sum_{j=0}^n\beta_j(R)|a_j|.
    \end{equation}
    Therefore, by Lemma \ref{lem:Q_theta},
    \[
        \frac{2}{\pi}\norm{p}_{L^1}
        =\frac{1}{2\pi}\int_0^{2\pi}
        \norm{Q_\theta}_{L^1} \,d\theta
        \ge\frac{2}{\pi}
        \sum_{j=0}^n\beta_j(R)|a_j|,
    \]
    which implies
    \[
        \norm{p}_{L^1} \ge\sum_{j=0}^n\beta_j(R)|a_j|.
    \]
\end{proof}

We can now prove the remaining equivalence in Theorem \ref{thm:main}.

\begin{proof}[Proof of Theorem \ref{thm:main}]
    We will first prove that condition (2) implies (1). Suppose that if $|a_j| \ge b_j$, then $\norm{p}_{L^1} \ge \norm{R}_{L^1}$. For $0 \le j \le n$ and  $\varepsilon > 0$, consider the polynomial $R(z)+\varepsilon z^j$. Since $b_j \ge 0$, $|b_j + \varepsilon| = b_j + \varepsilon \ge b_j$.  Therefore, if we take $p(z) = R(z) + \varepsilon z^j$, then by hypothesis, 
    \[
        \norm{R+ \varepsilon z^j}_{L^1} \ge\norm{R}_{L^1}.
    \]
    Rearranging and dividing by $\varepsilon > 0$, and taking the limit as $\varepsilon \to 0^+$, we obtain
    \[
    \lim_{\varepsilon \to 0^{+}} \frac{\norm{R + \varepsilon z^j}_{L^1} - \norm{R}_{L^1}}{\varepsilon} \ge 0.
    \]
    By Lemma \ref{lem:first_variation}, we conclude $\beta_j(R) \ge 0$.

    Conversely, suppose that $\beta_j(R)\ge 0$ for
    every $0\le j\le n$. By Proposition
    \ref{prop:arbitrary_complex}, we have
    \[
        \norm{p}_{L^1} \ge\sum_{j=0}^n\beta_j(R)|a_j|.
    \]
    In particular, if $|a_j|\ge b_j$ for every
    $0\le j\le n$, then
    \[
        \norm{p}_{L^1} \ge\sum_{j=0}^n\beta_j(R)|a_j| \ge\sum_{j=0}^n\beta_j(R)b_j
        =\norm{R}_{L^1},
    \]
    where the last equality follows from Lemma \ref{lem:weight_sum}.
\end{proof}

\section{The Dirichlet kernel}
\label{sec:dirichlet_kernel}
We next restrict our attention to the special case when $R(z)$ is the Dirichlet kernel $D_n(z)$. We first prove that the Dirichlet kernel minimizes the $L^1$ norm of complex polynomials with coefficients of modulus at least 1.

\subsection{Minimum $L^1$ norm}

We first prove the positivity of the weights associated with the Dirichlet kernel.

\begin{lemma}\label{lem:dirichlet_weights}
    Let $D_n(z)=\sum_{j=0}^n z^j$. Then, for $0\le j\le n$,
    \[
        \beta_j(D_n)=
        \begin{cases}
            \displaystyle
            \frac{\tan\left(
            \frac{\pi}{n+1}(j-n/2)\right)}
            {\pi(j-n/2)}, & j\ne n/2,\\[8pt]
            \displaystyle\frac{1}{n+1}, & j=n/2.
        \end{cases}
    \]
    In particular, $\beta_j(D_n)>0$ for $0\le j\le n$.
\end{lemma}

\begin{proof}
    Let $N=n+1$ and define
    \begin{equation}\label{eq:s_n_def}
        s_n(e^{it}) = \frac{D_n(e^{it})}{|D_n(e^{it})|} \quad \text{a.e. on } \T.
    \end{equation}
    Since
    \[
        D_n(e^{it}) = \frac{e^{iNt}-1}{e^{it}-1} = e^{int/2}\frac{\sin(Nt/2)}{\sin(t/2)}, \qquad 0 < t < 2 \pi,
    \]
    we have
    \begin{equation}\label{eq:s_n_alternative}
        s_n(e^{it}) = e^{int/2} \sgn\left(\sin(Nt/2)\right)
    \end{equation}
    almost everywhere. By definition of $\beta_j(D_n)$,
    \[
        \beta_j(D_n) = \frac{1}{2\pi}\int_0^{2\pi} e^{ijt}\overline{s_n(e^{it})}\,dt
        = \frac{1}{2\pi}\int_0^{2\pi} e^{i(j-n/2)t}\sgn(\sin(Nt/2))\,dt.
    \]
    Let $q=j-n/2\ne 0$ and set $x=2\pi q/N$.  Splitting the integral into intervals $(2 \pi k/N, 2\pi(k+1)/N)$, where $\sin(Nt/2)$ has sign $(-1)^k$, 
    \[
    \beta_j(D_n) = \frac{1}{2\pi}\sum_{k=0}^{N-1}(-1)^k \int_{2\pi k/N}^{2\pi(k+1)/N}e^{iqt}\,dt.
    \]
    Since $(-e^{ix})^N =(-1)^{N+2q} = -1$ and $|x| < \pi$, by the geometric sum formula,
    \[
    \beta_j(D_n) =\frac{e^{ix}-1}{2\pi iq} \sum_{k=0}^{N-1}(-e^{ix})^k =\frac{1}{\pi iq}\frac{e^{ix}-1}{e^{ix}+1}
        =\frac{1}{\pi q}\tan\left(\frac{\pi q}{N}\right).
    \]

    When $j=n/2$,  $N$ is odd, and therefore,
    \[
    \beta_{n/2}(D_n) =\frac{1}{N}\sum_{k=0}^{N-1}(-1)^k =\frac{1}{N}.
    \]
    Positivity follows from $|\pi q/N| < \pi /2$.
\end{proof}

We can now prove that the minimum $L^1$ norm of degree $n$ polynomials with complex coefficients of modulus at least 1 is attained by the Dirichlet kernel.
\begin{corollary}\label{cor:dirichlet_minimum}
    Let $p(z) = \sum_{j=0}^n a_j z^j$ be a complex polynomial. If $|a_j|\ge 1$ for $0\le j\le n$, then
    \[
        \norm{p}_{L^1} \ge \norm{D_n}_{L^1}.
    \]
\end{corollary}

\begin{proof}
    By Lemma \ref{lem:dirichlet_weights}, we have
    $\beta_j(D_n)>0$ for $0\le j\le n$. By Theorem \ref{thm:main}, and because $|a_j|\ge 1$ by hypothesis for $0\le j\le n$,
    \[
        \norm{p}_{L^1} \ge \sum_{j=0}^n \beta_j(D_n)|a_j| \ge \sum_{j=0}^n \beta_j(D_n) = \norm{D_n}_{L^1},
    \]
    where the last equality follows from Lemma \ref{lem:weight_sum} with $R=D_n$.
\end{proof}

\subsection{Characterizing equality}
In this section, we characterize when equality is attained in Corollary \ref{cor:dirichlet_minimum}. The goal is to prove the remaining claims in Theorem \ref{thm:dirichlet}. We will first prove a few rigidity results as auxiliary lemmas, which we will use later. We will then characterize equality for conjugate reciprocal polynomials and then pass to arbitrary complex polynomials.

\subsubsection{Rigidity results related to $L^1$ equality}

\begin{lemma}
\label{lem:interpolation_equality}
Let $\sigma \in L^{\infty}(\T)$ satisfy the hypotheses of Proposition \ref{prop:real_strip}, and let
\[
T(t)=\xi_0+2\Re \sum_{k=1}^d \xi_k e^{ikt}
\]
be a nonzero real trigonometric polynomial.
Take $\mu$ and $q_k$ as in \eqref{eq:mu_qk_choice},
\[
\mu = \widehat{\sigma}(0) \ph (\xi_0) \in \R, \qquad q_k = \widehat{\sigma}(k) \ph (\xi_k) \quad (1 \le k \le d),
\]
and recall the definition of $ b(z)$ in \eqref{eq:H_star_G},
\[
b(z) = \tan\left(\frac{\pi}{4}
h(z)\right)
=\sum_{k\ge 0} \eta_k z^k.
\]
If 
\begin{equation}\label{eq:T_L1_equality_hypothesis}
    \norm{T}_{L^1} =\widehat{\sigma}(0)|\xi_0| +2\sum_{k=1}^d \widehat{\sigma}(k)|\xi_k|,
\end{equation}
then
\[
\norm{T_d(\eta)}=1,
\]
where $\eta= (\eta_0, \ldots, \eta_d)$ and $T_d(\eta)$ denotes the lower triangular Toeplitz matrix associated with $\eta$.
\end{lemma}

\begin{proof}
By Lemmas \ref{lem:construct_G} and \ref{lem:construct_G_2}, together with Proposition \ref{prop:removing_coeffcient}, there exists a function
$B\in\mathcal S$ whose first $d+1$ Taylor coefficients are $\eta_0,\ldots,\eta_d$. By the Carathéodory--Fejér interpolation theorem (Theorem \ref{thm:caratheodory_fejer}), this implies $\norm{T_d(\eta)} \le 1$.

Suppose for contradiction, that $\norm{T_d(\eta)} < 1$. Choose $\rho >0$ such that
\[
\norm{T_d(\eta)} <\rho<1.
\]
Since
\[
 \norm{T_d\left(\frac{\eta}{\rho}\right)} =\frac{\norm{T_d(\eta)}}{\rho}<1,
\]
by Theorem \ref{thm:caratheodory_fejer}, there exists an analytic function $F\in\mathcal S$ whose expansion is given by
\[
F(z)=\sum_{k=0}^d\frac{\eta_k}{\rho}z^k +\sum_{k \ge d+1} \varphi_k z^k.
\]
Define $B_\rho(z)=\rho F(z)$. Then
\[
B_\rho(z)=\sum_{k=0}^d\eta_kz^k + \sum_{k \ge d+1} \tilde{\varphi}_k z^k, \qquad \norm{B_\rho}_{L^\infty } \le\rho<1.
\]

Now define
\[
H(z)=\frac{4}{\pi}\arctan B_\rho(z).
\]
The inverse map $(4/\pi)\arctan$ maps $\D$ conformally onto the strip $\{w\in\C: \abs{\Re w} <1\}$.  Since $|B_\rho(z)|\le\rho<1$, and since $w \mapsto \abs{\Re \frac{4}{\pi} \arctan w}$ is continuous and $<1$ on the compact disc $\{|w| \le \rho \}$, there exists a constant $M_\rho<1$ such that
\[
\abs{\Re H(z)} \le M_\rho \qquad(z\in\D).
\]

Furthermore, $B_\rho(z)$ and $b(z)$ share the same first $d+1 $ Taylor coefficients. Applying Lemma \ref{lem:composition_analytic}, this implies that 
$H(z)$ and the polynomial $h(z)$ defined in \eqref{eq:H_star_G} have the same first $d+1$ Taylor coefficients (as in the proof of Proposition \ref{prop:real_strip}, $\frac{4}{\pi}\arctan b = h$ near $0$, and $\arctan$ is analytic at $B_\rho(0) = b(0)$). Therefore, we can write
\[
H(z)=\mu+2\sum_{k=1}^d q_kz^k +\sum_{k \ge d+1} \delta_k z^k.
\]

For $0<r<1$, define
\[
U_r(t)=\Re H(re^{it}).
\]
Repeating the Fourier orthogonality argument in the proof of Corollary \ref{cor:real_strip}, by \eqref{eq:T_Ur_integral},
\begin{equation}\label{eq:int_T_Ur_equality}
    \frac{1}{2\pi}\int_0^{2\pi}T(t)U_r(t)\,dt = \mu \xi_0+ 2\sum_{k=1}^d\Re (\xi_k\overline{q_k}) r^k  = \widehat{\sigma}(0) |\xi_0| + 2 \sum_{k=1}^d \widehat{\sigma}(k) |\xi_k|r^k.
\end{equation}
Since $|U_r(t)|\le M_\rho$,
\begin{equation}\label{eq:M_rho_bound}
    \frac{1}{2\pi}\int_0^{2\pi}T(t)U_r(t)\,dt \le \frac{1}{2\pi}\int_0^{2\pi} |T(t) U_r(t)|\,dt \le M_\rho \norm{T}_{L^1}.
\end{equation}
Letting $r\uparrow1$, and by \eqref{eq:int_T_Ur_equality} and \eqref{eq:M_rho_bound}, we have
\[
\widehat{\sigma}(0) |\xi_0| + 2 \sum_{k=1}^d \widehat{\sigma}(k) |\xi_k| \le M_\rho \norm{T}_{L^1}.
\]
By hypothesis \eqref{eq:T_L1_equality_hypothesis}, the left-hand side equals $\norm{T}_{L^1}$. Therefore,
\[
\norm{T}_{L^1} \le M_\rho\norm{T}_{L^1}.
\]
Since $T$ is nonzero, $\norm{T}_{L^1}>0$, and thus
\[
1\le M_\rho<1,
\]
which is a contradiction. We conclude that $\norm{T_d(\eta)}=1$.
\end{proof}

\begin{lemma}\label{lem:phase_rigidity}
Let $N\ge1$ and $0\le x<\pi/4$. Suppose $u_k\in\C$ and $v_k\ge0$
satisfy
\[
|u_k|\le v_k,\qquad 1\le k\le N,
\]
with $v_1>0$. If $x=0$, assume
$v_k=0$ whenever $k$ is even.

Write the expansions
\begin{equation}\label{eq:tan_eta}
   \tan\left(x+\sum_{k=1}^N u_kz^k\right) =\sum_{k\ge0}\eta_kz^k 
\end{equation}
and
\[
\tan\left(x+\sum_{k=1}^N v_kz^k\right) =\sum_{k\ge0}\alpha_kz^k.
\]
If
\begin{equation}\label{eq:eta_alpha_hypothesis}
    |\eta_k|=\alpha_k, \qquad 1\le k\le N,
\end{equation}
then there exists $\theta\in\R$ such that
\[
u_k=v_ke^{ik\theta}, \qquad 1\le k\le N.
\]
\end{lemma}

\begin{proof}
Write the Taylor expansion
\begin{equation}\label{eq:tan_x_y}
    \tan(x+y)=\sum_{r\ge0}c_ry^r.
\end{equation}
Recall that if $x \in (0, \pi/2)$, then $c_r>0$ for every $r$. If $x=0$, then $c_r>0$ for odd $r$ and $c_r=0$ for even $r$. Indeed, we have $c_0 = \tan x$, and since we can write $\frac{d}{dy}\tan(x+y) = \sum_{r=0}^\infty (r+1)c_{r+1} y^r$ and $\frac{d}{dy}\tan(x+y) = 1 + \tan^2(x+y)$, we have the identity
\[
1 + \left( \sum_{r=0}^\infty  c_r y^r \right)^2 = 1 + \sum_{r=0}^\infty \left( \sum_{j=0}^r c_j c_{r-j} \right) y^r = \sum_{r=0}^\infty (r+1)c_{r+1}y^r.
\]
Comparing coefficients, we have $c_1 = 1+ c_0^2 = 1+\tan^2 x > 0$, and 
\[
(r+1) c_{r+1} =\sum_{j=0}^r c_j c_{r-j}, \qquad (r \ge 1).
\]
The claims for positivity of $c_r$ follow by induction on $r$.

By \eqref{eq:tan_eta} and \eqref{eq:tan_x_y}, we can write the general expression for $\eta_k$ as
\[
\eta_k = \sum_{r=1}^k c_r \sum_{\substack{j_1 + \cdots + j_r = k \\ j_\ell \ge 1}} \prod_{\ell=1}^r u_{j_\ell}, \qquad 1 \le k \le N.
\]
Similarly, for $\alpha_k$,
\[
\alpha_k = \sum_{r=1}^k c_r \sum_{\substack{j_1 + \cdots + j_r = k \\ j_\ell \ge 1}} \prod_{\ell=1}^r v_{j_\ell}, \qquad 1 \le k \le N.
\]
Since $c_r\ge0$ and $|u_j|\le v_j$, by the triangle inequality,
\begin{equation}\label{eq:eta_triangle_ineq}
    |\eta_k|\le  \sum_{r=1}^k c_r \sum_{\substack{j_1 + \cdots + j_r = k \\ j_\ell \ge 1}} \prod_{\ell=1}^r |u_{j_\ell}| \le \sum_{r=1}^k c_r \sum_{\substack{j_1 + \cdots + j_r = k \\ j_\ell \ge 1}} \prod_{\ell=1}^r v_{j_\ell} = \alpha_k.
\end{equation}
By the hypothesis $|\eta_k| = \alpha_k$, equality holds throughout.

To prove the desired result, we first argue $|u_k| = v_k$ by contradiction. Suppose $|u_k| < v_k$. By substituting $y = \sum_{k=1}^N u_k z^k$  in \eqref{eq:tan_x_y}, we first observe that the linear term can be written as
\[
c_1 y = c_1 \sum_{k=1}^N u_k z^k.
\]
This implies that the term $c_1 u_k$ appears in the expression for $\eta_k$. By a similar argument, the term $c_1 v_k$ contributes to $\alpha_k$. If $|u_k| < v_k$, then $c_1 |u_k| < c_1 v_k$, and consequently, this would imply $|\eta_k| < \alpha_k$, contradicting the hypothesis \eqref{eq:eta_alpha_hypothesis}.

Since $v_1>0$, $|u_1| = v_1$ allows us to write
\begin{equation}\label{eq:u1_v1}
    u_1=v_1e^{i\theta}
\end{equation}
for some $\theta\in\R$.

Fix $1 \le k \le N$. If $v_k = 0$, then $u_k =0$ so $u_k = v_ke^{ik\theta}$. Now suppose $v_k > 0$. Since $|u_k| = v_k$, $u_k \ne 0$. If $x > 0$, then $c_k > 0$. If $x =0$, combined with the hypothesis that $v_k=0$ for even $k$, the assumption $v_k > 0$ forces $k$ to be odd. By the positivity of odd Taylor coefficients $c_k$ established for $x=0$, we have $c_k >0$ in this case as well.

By repeating a similar argument as before, we can see that the term $c_k u_1^k$ contributes to $\eta_k$. We also established that $c_1 u_k$ contributes to $\eta_k$. Since equality holds in the triangle inequality of \eqref{eq:eta_triangle_ineq} (the first inequality) and $c_k>0$, all nonzero terms contributing to $\eta_k$ must have the same argument. In particular, $c_1 u_k$ and $c_k u_1^k$ must have the same argument. From \eqref{eq:u1_v1}, 
\[
u_1^k=v_1^ke^{ik\theta},
\]
and thus
\[
u_k=v_ke^{ik\theta},
\]
as desired.
\end{proof}

\subsubsection{Conjugate reciprocal polynomials}

In the following lemmas, we will analyze the equality cases separately for even and odd cases. 
\begin{lemma}
\label{lem:even_equality}
Let $n=2m\ge 2$, and let
\[
p(z)=\sum_{j=0}^{2m}a_jz^j
\]
be a nonzero conjugate reciprocal polynomial. If
\begin{equation}\label{eq:conjugate_recirprocal_even_equality_hypothesis}
    \norm{p}_{L^1} =\sum_{j=0}^{2m}\beta_j(D_{2m})|a_j|,
\end{equation}
then
\[
p(z)=cD_{2m}(e^{i\theta }z)
\]
for $c\in \C \setminus \{0\}$ and $\theta \in\R$.
\end{lemma}

\begin{proof}
Since $p(z)$ is conjugate reciprocal, recall from \eqref{eq:T_def} that the centered polynomial
\[
T(t)=e^{-imt}p(e^{it}) =a_m+2\Re \sum_{k=1}^m a_{m+k} e^{ikt},
\]
is real-valued and $\norm{T}_{L^1} = \norm{p}_{L^1}$. By symmetry of the weights and by conjugate reciprocity, the hypothesis \eqref{eq:conjugate_recirprocal_even_equality_hypothesis} can be written as 
\begin{equation}\label{eq:T_norm_assumption}
    \norm{T}_{L^1} = \beta_{m}(D_{2m})|a_m| + 2 \sum_{k=1}^m \beta_{m+k}(D_{2m})  |a_{m+k}|.
\end{equation}
We will show that $p(z)$ vanishes at the zeros of $D_{2m}(e^{i\theta} z)$, for some $\theta \in \R$.

We first recall some additional notation we will use for the proof. Recall from \eqref{eq:sigma_star} and \eqref{eq:sigma_star_fourier},
\[
\sigma_*(t) = \sgn(e^{-imt} D_{2m}(e^{it})), \qquad \widehat{\sigma}_*(k) =\beta_{m+k}(D_{2m}) \quad (0 \le k \le m). 
\]
Recall that $\beta_{m+k}(D_{2m}) > 0$ by Lemma \ref{lem:dirichlet_weights}. Furthermore, by Lemma \ref{lem:dirichlet_weights}, $\widehat{\sigma}_*(0) = 1/(2m+1)<1$. 
Following \eqref{eq:H_star_G}, let
\[
H_*(z) = \widehat{\sigma}_*(0) + 2 \sum_{k \ge 1} \widehat{\sigma}_*(k) z^k, \qquad G(z) = \Phi(H_*(z)) = \tan \bigg(\frac{\pi H_*(z)}{4} \bigg) = \sum_{k \ge 0}\alpha_k z^k.
\]
We have $\alpha_k >0$ for $0 \le k \le m$. Indeed, $\alpha_0 = \tan(\pi \widehat{\sigma}_*(0)/4) > 0$, and for $1 \le k \le m$, every contribution to $\alpha_k$ in \eqref{eq:G_b_taylor_expansion} is nonnegative (see the proof of Lemma \ref{lem:construct_G_2}). Therefore, retaining the term with $p=1$ in \eqref{eq:G_b_taylor_expansion}, we have $\alpha_k \ge \frac{\pi}{2} \widehat{\sigma}_*(k) > 0$. For $1 \le k \le m$, let
\begin{equation}\label{eq:mu_def}
    \mu = \widehat{\sigma}_*(0) \ph(a_m) = \beta_{m}(D_{2m})\ph(a_m), \quad q_k = \widehat{\sigma}_*(k) \ph(a_{m+k}) = \beta_{m+k}(D_{2m}) \ph(a_{m+k}), 
\end{equation}
and write
\begin{equation}\label{eq:b_expansion_eta}
    b(z) = \tan \bigg(\frac{\pi}{4} \bigg(\mu + 2 \sum_{k=1}^m q_k z^k \bigg)\bigg) = \sum_{k\ge 0} \eta_k z^k.
\end{equation}

We claim $|\eta_k| = \alpha_k$ for $0 \le k \le m$. First, by Lemma \ref{lem:interpolation_equality} (applicable since $T \ne 0$, as $|T(t)| = |p(e^{it})|$ and $p \ne 0$) and the hypothesis \eqref{eq:T_norm_assumption}, we have $\norm{T_m(\eta)}=1$. Furthermore, because $G \in \mathcal S$, we also have $\norm{T_m(\alpha)} \le 1$ by Theorem \ref{thm:caratheodory_fejer}.  By Lemma \ref{lem:construct_G_2}, we know $|\eta_k| \le \alpha_k$ and thus the elements of the Toeplitz matrices satisfy $|T_m(\eta)_{ij}| \le T_m(\alpha)_{ij}$ by construction. This implies 
\[
1 = \norm{T_m(\eta)} \le \norm{T_m(\alpha)} \le 1,
\]
which forces $\norm{T_m(\eta)} = \norm{T_m(\alpha)}=1$. Therefore, by Lemma \ref{lem:matrix_equality}, we have 
\begin{equation}\label{eq:beta_k_alpha_k}
    |\eta_k| = \alpha_k, \qquad  0 \le k \le m.
\end{equation}

We next show $a_m \ne 0.$ Otherwise, if $a_m=0$, then by \eqref{eq:mu_def}, $\mu = 0$ and thus $\eta_0 = 0$. This contradicts $|\eta_0| = \alpha_0 =\tan(\pi \beta_m(D_{2m})/4)> 0$. Since $p$ is conjugate reciprocal, the coefficient $a_m \in \R$ so $a_m$ can either be positive or negative. By replacing $p$ by $-p$ if necessary, and observing that replacing $p$ by $-p$ does not change the $L^1$ norm, conjugate reciprocity, or the weighted coefficient sum, we can assume $a_m > 0$ without loss of generality. Thus $\ph(a_m) = 1$, and by \eqref{eq:mu_def},  $\mu = \beta_m(D_{2m})$.

Set
\[
x=\frac{\pi \beta_m(D_{2m})}{4}, \qquad u_k=\frac{\pi q_k}{2}, \qquad v_k=\frac{\pi \beta_{m+k}(D_{2m})}{2}>0.
\]
By definition, $|u_k| \le v_k$ by \eqref{eq:mu_def}. By Lemma \ref{lem:composition_analytic}, truncating $H_*$ at degree $m$ does not change the first $m+1$ Taylor coefficients of $\Phi(H_*)$. Therefore, $\alpha_0, \ldots, \alpha_m$ are also the coefficients of 
\[
\tan \left(x + \sum_{k=1}^m v_k z^k \right).
\]
By \eqref{eq:beta_k_alpha_k}, $u_k, v_k, \eta_k, \alpha_k$ satisfy the hypotheses of Lemma \ref{lem:phase_rigidity}, and therefore, there exists $\theta \in \R$ such that 
\[
u_k = v_k e^{ik\theta}, \qquad 1 \le k \le m.
\]
Equivalently, by definition, 
\begin{equation}\label{eq:even_phase}
    q_k = \beta_{m+k}(D_{2m}) e^{ik\theta}, \qquad 1 \le k\le m.
\end{equation}

Let $g(t) = \sigma_*(t+\theta)$. By a change of variables $u = t+ \theta$ and the $2\pi$-periodicity of $\sigma_*$,
\[
\widehat{g}(k) = e^{ik\theta} \widehat{\sigma}_*(k) = \beta_{m+k}(D_{2m}) e^{ik\theta} = q_k, \qquad 1 \le k \le m.
\]
Similarly, $\widehat{g}(0) = \widehat{\sigma}_*(0) = \beta_m(D_{2m})$.
By Fourier orthogonality, and using $T(t) = a_m + \sum_{k=1}^m (a_{m+k}e^{ikt} + \overline{a_{m+k}} e^{-ikt})$,
\begin{equation}\label{eq:norm_T}
    \begin{aligned}
    \frac{1}{2\pi} \int_0^{2\pi} T(t) g(t) \, dt &=\frac{a_m}{2\pi} \int_0^{2\pi} g(t) \, dt + \sum_{k=1}^m \frac{a_{m+k}}{2\pi} \int_0^{2\pi} e^{ikt}g(t) \, dt + \sum_{k=1}^m \frac{\overline{a_{m+k}}}{2\pi} \int_0^{2\pi} e^{-ikt} g(t) \, dt \\
    &= a_m \beta_m(D_{2m})  + 2\Re \sum_{k=1}^m (a_{m+k}\overline{q_k}) \\
    &= |a_m| \beta_m(D_{2m})  + 2 \sum_{k=1}^m  \beta_{m+k}(D_{2m})  |a_{m+k}| \\
    &= \norm{T}_{L^1},
\end{aligned}
\end{equation}
where the last equality follows from the hypothesis \eqref{eq:T_norm_assumption}. 

Recall that $\sigma_*$ changes sign at the $2m$ distinct zeros of the centered Dirichlet kernel $e^{-imt}D_{2m}(e^{it})$, which are
\[
\frac{2\pi j}{2m+1}, \qquad j=1,\ldots,2m.
\]
Therefore,  $\sigma_*(t+\theta)$ changes sign at 
\[
t_j = \frac{2\pi j}{2m+1} - \theta, \qquad j = 1, \ldots, 2m.
\]
Applying Lemma \ref{lem:sign_change_rigidity} to $T$ and $g$, $T$ vanishes at every sign change of $g$, so $T(t_j)=0$. Since $e^{-imt} \ne 0$, this implies $p(e^{it_j}) = 0$ for $j = 1, \ldots, 2m$. Thus, $p$ vanishes at the $2m$ distinct points
\[
z_j = e^{it_j} = e^{-i\theta} e^{2\pi i j/(2m+1)}, \quad j = 1, \ldots, 2m,
\]
which are exactly the zeros of $D_{2m}(e^{i\theta}z)$. Since $p$ is nonzero and has degree at most $2m$, we conclude that
\[
p(z)=cD_{2m}(e^{i\theta}z)
\]
for some $c \in \C \setminus \{0\}$.
\end{proof}

To prove the odd case, we first prove an auxiliary lemma.

\begin{lemma}\label{lem:toeplitz_parity}
Let $n=2m+1\ge1$, and suppose $c_0,\ldots,c_n\in\C$ satisfy $c_{2j}=0$
for $0\le j\le m$. Then
\[
\norm{T_n(c)} = \norm{T_m(c_1,c_3,\ldots,c_n)}.
\]
\end{lemma}

\begin{proof}
Recall that $T_n(c)$ has entries $c_{i-j}$, where $c_{i-j}=0$ for $i<j$. Since all even coefficients $c_{2j}$ vanish by hypothesis, a nonzero entry can
occur only when $i-j$ is odd. This implies that $i$ and $j$ have opposite parity.

Reorder the rows and columns of $T_n(c)$ so that all the even indices precede the odd indices: $0, 2, 4, 6, \ldots, n-1, 1, 3, 5, \ldots, n$. Then the reordered matrix has the form 
\[
M=
\begin{pmatrix}
0&C\\
B&0
\end{pmatrix}.
\]
The block matrix $B$ has odd-indexed rows and even-indexed columns. Its row $r$ corresponds to the original row $2r+1$ in $T_n(c)$ and its column $s$ corresponds to the original column $2s$. Therefore,
\[
B_{rs} = (T_n(c))_{2r+1, 2s} = c_{2(r-s)+1},
\]
for $r\ge s$, and $B_{rs}=0$ otherwise. We can also observe that $B$ is a lower triangular Toeplitz matrix associated with $(c_1, c_3, \ldots, c_n)$.
Similarly, the block matrix $C$ has even-indexed rows and odd-indexed columns, so 
\[
C_{rs}= (T_n(c))_{2r, 2s+1}=c_{2(r-s)-1}.
\]
In particular, the first row of $C$ vanishes, and
\[
C_{rs}=B_{r-1,s}, \qquad 1\le r\le m.
\]

If $m=0$, then $C=0$, so $\norm{C} \le \norm{B}$. For $m\ge 1$, let  $x\in\C^{m+1}$. We can write 
\[Bx=
\begin{pmatrix}
    (Bx)_0 \\(Bx)_1 \\  \vdots \\ (Bx)_m
\end{pmatrix}, \qquad Cx=
\begin{pmatrix}
    0 \\ (Bx)_0 \\ \vdots \\ (Bx)_{m-1}
\end{pmatrix},
\]
so computing the norms,
\[
\norm{Cx}_{\ell^2}^2 =\sum_{r=0}^{m-1}|(Bx)_r|^2 \le\norm{Bx}_{\ell^2}^2.
\]
This holds for any $x\in \C^{m+1}$ so $\norm{C}\le\norm{B}$.

We claim $\norm{M} = \max \{\norm{B}, \norm{C} \}$. For any $x, y \in \C^{m+1}$, if we write $v = (x,y)$, we have 
\begin{equation}\label{eq:Mv}
Mv = \begin{pmatrix}
 0 & C \\ B & 0
\end{pmatrix} \begin{pmatrix}
    x \\y
\end{pmatrix} = \begin{pmatrix}
    Cy \\ Bx
\end{pmatrix}.
\end{equation}
Therefore,
\begin{align*}
    \norm{Mv}_{\ell^2}^2 &= \norm{Cy}_{\ell^2}^2 + \norm{Bx}_{\ell^2}^2 \\
    &\le \norm{C}^2 \norm{y}_{\ell^2}^2 + \norm{B}^2 \norm{x}_{\ell^2}^2 \\
    &\le \max \{\norm{B}^2, \norm{C}^2 \} (\norm{x}_{\ell^2}^2 + \norm{y}_{\ell^2}^2) \\
    &\le \max \{\norm{B}^2, \norm{C}^2 \} \norm{v}_{\ell^2}^2.
\end{align*}
After taking square roots this implies 
\begin{equation}\label{eq:M_norm}
    \norm{M} \le \max \{\norm{B}, \norm{C} \}.
\end{equation}
For the reverse direction, since \eqref{eq:Mv} holds for any $x,y \in \C^{m+1}$, taking $y= 0$ yields 
\[
\norm{M \begin{pmatrix}
    x \\ 0
\end{pmatrix}}_{\ell^2} = \norm{Bx}_{\ell^2}.
\]
Taking the supremum over $x$, we have $\norm{M} \ge \norm{B}$. Similarly, by taking $x =0$, we have $\norm{M} \ge \norm{C}$. Therefore,
\begin{equation}
    \norm{M} \ge \max \{\norm{B}, \norm{C} \}.
\end{equation}
Together with \eqref{eq:M_norm}, this yields $\norm{M} = \max \{\norm{B}, \norm{C} \}$. We previously proved $\norm{C} \le \norm{B}$ so this implies $\norm{M} = \norm{B}$.

Finally, row and column permutations preserve the operator norm, so
\[
\norm{T_n(c)}= \norm{M} = \norm{B} =\norm{T_m(c_1,c_3,\ldots,c_n)}.
\]
\end{proof}

\begin{lemma}\label{lem:odd_equality}
Let $n=2m+1\ge1$, and let
\[
p(z)=\sum_{j=0}^n a_jz^j
\]
be a nonzero conjugate reciprocal polynomial. If
\[
\norm{p}_{L^1}=\sum_{j=0}^n \beta_j(D_n) |a_j|,
\]
then
\[
p(z)=cD_n(e^{i\theta}z)
\]
for $c\in \C \setminus \{0\}$ and $\theta\in\R$.
\end{lemma}

\begin{proof}
The proof follows a similar strategy as the even case, but we cannot directly apply Lemma \ref{lem:matrix_equality} because there are some zero entries. We will use Lemma \ref{lem:toeplitz_parity} to circumvent this issue.

Since $p(z)$ is conjugate reciprocal, the function
\[
T(t)=e^{-int}p(e^{2it}) =\sum_{j=0}^{n} a_j e^{i(2j-n)t} = 2\Re  \sum_{\substack{1\le k\le n\\k\text{ odd}}}
a_{(n+k)/2}e^{ikt}
\]
is real-valued, and $\norm{T}_{L^1} =\norm{p}_{L^1}$.

We will use $\sigma_n(t)$ defined in \eqref{eq:sigma_n}, with $R = D_{n}$:
\[
\sigma_n(t)=  \sgn \left(e^{-int}D_n(e^{2it})\right).
\]
Recall from \eqref{eq:sigma_n_fourier}, 
\[
\widehat{\sigma}_n(k)=
        \begin{cases}
            \beta_{(n+k)/2}(D_n), & k\text{ odd},\\
            0, & k\text{ even},
        \end{cases}
        \qquad 0\le k\le n.
\]
Let $H_*$ be defined as in \eqref{eq:H_star_G}, and write
\[
G(z)=\tan\left(\frac{\pi H_*(z)}4\right) =\sum_{k\ge0}\alpha_kz^k.
\]
By \eqref{eq:sigm_n_translation} and the argument following it, $\widehat{\sigma}_n(k) = 0$ for every even $k \in \Z$. Therefore $H_*$ is odd, and since $\Phi$ is odd, $G=\Phi(H_*)$ is also odd, and it follows that $\alpha_{2j}=0$ for $j\ge 0$.

For odd $1\le k\le n$, define
\[
q_k= \beta_{(n+k)/2}(D_n) \ph \left(a_{(n+k)/2}\right),
\]
and write
\[
\tan\left( \frac{\pi}{2} \sum_{\substack{1\le k\le n\\k\text{ odd}}} q_kz^k \right) =\sum_{k\ge0}\eta_kz^k.
\]
This function is odd, so $\eta_{2j}=0$.  By Lemma \ref{lem:construct_G_2},
\begin{equation}\label{eq:eta_alpha_odd}
    |\eta_k|\le\alpha_k, \qquad 1\le k\le n,\quad k\text{ odd}.
\end{equation}

We first claim $|\eta_k| = \alpha_k$ for odd $1 \le k \le n$. First, by \eqref{eq:conjugate_reciprocal_odd}, the hypothesis $\norm{p}_{L^1} =\sum_{j=0}^n \beta_j(D_n)|a_j|$
implies
\[
\norm{T}_{L^1} = 2\sum_{\substack{1\le k\le n\\k\text{ odd}}} \widehat{\sigma}_n(k)|a_{(n+k)/2}|.
\]
By Lemma \ref{lem:interpolation_equality} (applicable since $T \ne 0$, as $|T(t)| = |p(e^{2it})|$ and $p \ne 0$), $\norm{T_n(\eta)}=1$. Furthermore, since $G\in\mathcal S$, Theorem \ref{thm:caratheodory_fejer} implies $\norm{T_n(\alpha)}\le1$.

Applying Lemma \ref{lem:toeplitz_parity} to $\alpha$ and $\eta$, and by \eqref{eq:eta_alpha_odd}, we have 
\[
1=\norm{T_n(\eta)} =\norm{T_m(\eta_1,\eta_3,\ldots,\eta_n)} \le\norm{T_m(\alpha_1,\alpha_3,\ldots,\alpha_n)} =\norm{T_n(\alpha)}
\le1.
\]
Since $\alpha_k>0$ for every odd $1\le k\le n$ (indeed $\alpha_k \ge \frac{\pi}{2}\widehat{\sigma}_n(k) > 0$, as in the proof of Lemma \ref{lem:even_equality}), applying Lemma
\ref{lem:matrix_equality} to the matrices $T_m(\eta_1, \eta_3, \ldots, \eta_n)$ and $T_m(\alpha_1, \alpha_3, \ldots, \alpha_n)$ implies
\begin{equation}\label{eq:odd_coefficient_equality}
|\eta_k|=\alpha_k, \qquad 1\le k\le n,\quad k\text{ odd}.
\end{equation}

For odd $1\le k\le n$, set
\[
u_k=\frac{\pi q_k}{2},
\qquad
v_k=\frac{\pi}{2} \beta_{(n+k)/2}(D_n)>0,
\]
and set $u_k = v_k = 0$ for even $k$. By Lemma \ref{lem:composition_analytic}, truncating $H_*$ at degree $n$ does not change the first $n+1$ Taylor coefficients of $\Phi(H_*)$. Therefore, $\alpha_0, \ldots, \alpha_n$ are also the coefficients of 
\[
\tan \left(\sum_{k=1}^n v_k z^k \right).
\]
Since $\eta_k = \alpha_k = 0$ for even $k$, \eqref{eq:odd_coefficient_equality} holds for all $1 \le k \le n$.
Applying Lemma \ref{lem:phase_rigidity} with $x=0$, this implies that there exists $\tau \in \R$ such that 
\[
u_k = v_k e^{ik \tau}, \qquad 1 \le k \le n.
\]
Equivalently,
\begin{equation}\label{eq:odd_phase}
q_k= \beta_{(n+k)/2}(D_n) e^{ik\tau}, \qquad 1\le k\le n,\quad k\text{ odd}.
\end{equation}

Let $g(t)=\sigma_n(t+\tau).$ By a change of variables $u = t+\tau$ and the $2\pi$-periodicity of $\sigma_n$,
\[
\widehat g(k) =e^{ik\tau}\widehat\sigma_n(k) =\beta_{(n+k)/2}(D_n) e^{ik\tau} =q_k,
\]
for odd $1 \le k \le n$. Therefore, by Fourier orthogonality,
\begin{equation}\label{eq:norm_T_odd}
    \frac1{2\pi}\int_0^{2\pi} T(t)g(t)\,dt=2\Re \sum_{\substack{1\le k\le n\\k\text{ odd}}} a_{(n+k)/2}\overline{q_k} =2\sum_{\substack{1\le k\le n\\k\text{ odd}}} \beta_{(n+k)/2}(D_n) |a_{(n+k)/2}|=\norm{T}_{L^1},
\end{equation}
where the last equality follows from hypothesis and the symmetry $\beta_j(D_n) = \beta_{n-j}(D_n)$.

Recall that when $t \not \in \pi \Z$,
\[
e^{-int}D_n(e^{2it}) =\frac{\sin((n+1)t)}{\sin t},
\]
and the expression on the right hand side extends continuously when $t \in \pi \Z$. Therefore, $\sigma_n(t)$ changes sign at the $2n$ distinct points
\[
\frac{\pi j}{n+1}, \qquad 1\le j\le2n+1,\quad j\ne n+1.
\]
$\sigma_n(t + \tau)$ changes sign at
\[
t_j=\frac{\pi j}{n+1}-\tau, \qquad 1\le j\le2n+1,\quad j\ne n+1.
\]
By Lemma \ref{lem:sign_change_rigidity}, $T$ vanishes at every sign change of $\sigma_n(t + \tau)$, and thus $T(t_j)=0$. This implies $p(e^{2it_j})=0$.
Since $e^{2i(t_j+\pi)}=e^{2it_j}$, these points yield the $n$ distinct zeros
\[
z_j=e^{-2i\tau}e^{2\pi ij/(n+1)}, \qquad j=1,\ldots,n,
\]
of $p$. These are exactly the zeros of $D_n(e^{2i\tau}z)$.

Since $p$ is nonzero and has degree at most $n$, it follows that
\[
p(z)=cD_n(e^{2i\tau}z)
\]
for some $c \in \C \setminus \{0\}$. Renaming $2\tau$ as $\theta$ completes the proof.
\end{proof}

\subsubsection{Arbitrary complex polynomials}

We can now prove Theorem \ref{thm:dirichlet}.

\begin{proof}[Proof of Theorem \ref{thm:dirichlet}]
    The case $n=0$ is immediate. Assume $n \ge 1$. Recall from the proof of Corollary \ref{cor:dirichlet_minimum} that if $|a_j|\ge 1$ for
    $0\le j\le n$, then
    \[
        \norm{p}_{L^1} \ge \sum_{j=0}^n \beta_j(D_n)|a_j| \ge \sum_{j=0}^n \beta_j(D_n) = \norm{D_n}_{L^1}.
    \]

    We now prove that if equality holds, then the minimizing polynomial must be a unimodular multiple of the rotated Dirichlet kernel. Suppose that $\norm{p}_{L^1} =\norm{D_n}_{L^1}$.
    Then equality holds in both inequalities above. Since $\beta_j(D_n)>0$ by Lemma \ref{lem:dirichlet_weights}, equality in the
    second inequality implies 
    \begin{equation}\label{eq:aj_1}
        |a_j|=1
    \end{equation}
    for every $j$. Equality in the first inequality implies 
    \begin{equation}\label{eq:equality_assumption}
        \norm{p}_{L^1} = \sum_{j=0}^n \beta_j(D_n)|a_j|.
    \end{equation}

    Recall the chain of inequalities \eqref{eq:Q_ineq} in Proposition \ref{prop:arbitrary_complex} with $R = D_n$,
    \begin{equation}\label{eq:equality_estimate}
        \begin{aligned}
        \frac{2}{\pi}\norm{p}_{L^1} &= \frac{1}{2\pi} \int_0^{2\pi} \norm{Q_\theta}_{L^1} \, d\theta \\
        &\ge \frac{1}{2\pi} \int_0^{2\pi} \sum_{j=0}^n \beta_j(D_n) \frac{1}{2}|a_j + e^{i\theta} \overline{a_{n-j}}| \, d\theta \\
        &\ge \frac{1}{\pi}\sum_{j=0}^n \beta_j(D_n)(|a_j| + |a_{n-j}|) \\
        &= \frac{2}{\pi}\sum_{j=0}^n \beta_j(D_n) |a_j|.
    \end{aligned}
    \end{equation}
    By \eqref{eq:equality_assumption}, all these inequalities must be equalities. By the equality condition in Lemma \ref{lem:average_modulus}, 
    \begin{equation}\label{eq:a_j_a_nj}
        |a_j|=|a_{n-j}|, \qquad 0\le j\le n.
    \end{equation}

    Define
    \[
        E(\theta) = \norm{Q_\theta}_{L^1} - \sum_{j=0}^n \beta_j(D_n) \left|
        \frac{a_j+e^{i\theta}\overline{a_{n-j}}}{2} \right|.
    \]
    By Proposition \ref{prop:conjugate_reciprocal_both_degrees} with $p =Q_\theta$  and $R=D_n$, we have $E(\theta)\ge 0$ for every $\theta\in[0,2\pi]$.
    Equality in \eqref{eq:equality_estimate} also implies
    \[
        \frac{1}{2\pi}\int_0^{2\pi} E(\theta)\,d\theta=0.
    \]

    We claim that $E$ is continuous. The weighted  sum $\sum_{j=0}^n \beta_j(D_n)|a_j + e^{i\theta} \overline{a_{n-j}}|/2$ is continuous because
    it is a finite sum of continuous functions of $\theta$.
    Next, for $\norm{Q_\theta}_{L^1}$, fix $\varphi\in[0,2\pi]$.
    Using $\norm{p^*}_{L^1}=\norm{p}_{L^1}$, the definition of
    $Q_\theta$, and the reverse triangle inequality,
    \begin{align*}
        \left|\norm{Q_\theta}_{L^1} -\norm{Q_\varphi}_{L^1} \right|
        &\le \norm{Q_\theta-Q_\varphi}_{L^1}\\
        &\le \frac{1}{2} |e^{-i\theta/2}-e^{-i\varphi/2}|\norm{p}_{L^1}  + \frac{1}{2} |e^{i\theta/2}-e^{i\varphi/2}|\norm{p^*}_{L^1} \\
        &= |e^{i\theta/2} - e^{i\varphi/2}|\norm{p}_{L^1}
        \longrightarrow 0
        \qquad (\theta\to\varphi).
    \end{align*}
    Thus, $E$ is continuous and nonnegative, with integral zero. This implies
    \[
        E(\theta)=0 \qquad
        \text{for every }\theta\in[0,2\pi].
    \]

    Choose $j$ with $a_j\ne 0$. By \eqref{eq:a_j_a_nj}, $a_{n-j}\ne 0$ and
    $|-a_j/\overline{a_{n-j}}|=1$. Therefore, there exists $\theta_0 \in[0,2\pi)$ such that
    \[
        e^{i\theta_0} = -\frac{a_j}{\overline{a_{n-j}}}.
    \]
    Recall that the coefficient of $z^j$ in $Q_\theta$ is given by
    \[
    \frac{1}{2}e^{-i \theta/2}(a_j + e^{i\theta}\overline{a_{n-j}}).
    \]
    By the choice of $\theta_0$, the coefficient of $z^j$ in $Q_{\theta_0}$ vanishes.

    We claim $Q_{\theta_0} \equiv 0$. Suppose for contradiction that $Q_{\theta_0}\ne 0$.  Since $Q_{\theta_0}=Q_{\theta_0}^*$ and $E(\theta_0)=0$, by Lemma \ref{lem:even_equality} or Lemma \ref{lem:odd_equality}, 
    \[
        Q_{\theta_0}(z)=cD_n(e^{i\tau}z) = \sum_{\ell=0}^n ce^{i\ell \tau}z^\ell,
    \]
    for some $c \in \C \setminus  \{0\}$ and $\tau\in\R$. In particular, the coefficient of $z^j$ is $ce^{ij\tau} \ne 0$, which contradicts the choice of $\theta_0$. As a result, $Q_{\theta_0}\equiv 0$.

    By definition of $Q_{\theta_0}$ in
    \eqref{eq:Q_theta_def}, this implies
    \begin{equation}\label{eq:p_star_p}
        p^*(z)=-e^{-i\theta_0}p(z).
    \end{equation}
    Choose $\lambda\in\C$ such that $|\lambda|=1$ and $\lambda^2=-e^{-i\theta_0}$, or equivalently, $-\overline{\lambda}e^{-i\theta_0} = \lambda$.
    Then, by \eqref{eq:p_star_p},
    \[
        (\lambda p)^* = \overline{\lambda}p^* = -\overline{\lambda}e^{-i\theta_0}p = \lambda p.
    \]
    This implies that $\lambda p $ is conjugate reciprocal. 
    Therefore, by \eqref{eq:equality_assumption},
    \[
        \norm{\lambda p}_{L^1} = \norm{p}_{L^1} = \sum_{j=0}^n \beta_j(D_n)|a_j| = \sum_{j=0}^n \beta_j(D_n)|\lambda a_j|.
    \]
    Since $\lambda p$ is conjugate reciprocal and satisfies equality, applying Lemma \ref{lem:even_equality} or Lemma \ref{lem:odd_equality}, we obtain
    \[
        \lambda p(z)=cD_n(e^{i\tau}z)
    \]
    for $c \in \C \setminus \{0\}$ and $\tau\in\R$. Dividing by $\lambda$ and relabeling the constant $c$, we conclude that
    \[
        p(z)=cD_n(e^{i\tau}z).
    \]
    Since $|a_j|=1$ for every $j$ by \eqref{eq:aj_1}, comparing coefficients gives $|c|=1$. Thus, for some $\gamma\in\R$,
    \[
        p(z)=e^{i\gamma}D_n(e^{i\tau}z).
    \]

    Conversely, suppose that $p(z)=e^{i\gamma}D_n(e^{i\tau}z)$. Then $|a_j| = 1$ for every $j$, and since $|e^{i\gamma}| = 1$, by rotation invariance of the $L^1$ norm,
    \[
        \norm{p}_{L^1} =\norm{D_n}_{L^1}.
    \]

    For the final claim, since
    \[
        p(z)=e^{i\gamma}D_n(e^{i\tau}z) =\sum_{j=0}^n e^{i\gamma}e^{ij\tau}z^j,
    \]
    comparing coefficients gives $a_j=e^{i\gamma}e^{ij\tau}$.
    If $a_0=1$, then $e^{i\gamma}=1$. Furthermore, $a_1=1$ implies $e^{i\tau}=1$.
    Consequently, if $a_0 = a_1 = 1$, then $a_j=1$ for every $j$, and therefore
    $p(z)=D_n(z)$.
\end{proof}

\appendix
\section{Proof of weight properties}
\label{sec:appendix_weights}

In this section, we list some properties of the weights $\beta_j(R)$ we will use throughout the manuscript. The proof of Lemma \ref{lem:weight_properties} is trivial and will be omitted.

\begin{restatable}{lemma}{weightproperties}\label{lem:weight_properties}
    For $0 \le j \le n$, the weights $\beta_j(R)$ satisfy
    \begin{enumerate}
        \item $\beta_j(R) \in \R$,
        \item $\beta_j(R) = \beta_{n-j}(R)$,
        \item $\beta_j(R) \in [-1,1]$.
    \end{enumerate}
\end{restatable}

We have the following characterization of the $L^1$ norm of $R$ using the weights $\beta_j(R)$.
\begin{restatable}{lemma}{weightsum}\label{lem:weight_sum}
    We have the identity
    \[
    \norm{R}_{L^1} = \sum_{j=0}^n b_j \beta_j(R).
    \]
\end{restatable}

\begin{proof}
    Expanding the definition of $\beta_j(R)$,
   \[
   \sum_{j=0}^n b_j\beta_j(R) = \frac{1}{2\pi}\int_0^{2\pi}
        \bigg(\sum_{j=0}^n b_je^{ijt}\bigg)
        \frac{\overline{R(e^{it})}}{|R(e^{it})|}\,dt = \frac{1}{2\pi}\int_0^{2\pi}
        \frac{R(e^{it})\overline{R(e^{it})}}
        {|R(e^{it})|}\,dt = \frac{1}{2\pi}\int_0^{2\pi}|R(e^{it})|\,dt = \norm{R}_{L^1}.
   \]
\end{proof}

Alternatively, we can view the weights $\beta_j(R)$ as the first variation of the $L^1$ norm of $R(z)$ in the direction $z^j$.
\begin{restatable}{lemma}{firstvariation}\label{lem:first_variation}
    For $0 \le j \le n$, the derivative with respect to the real variable $\varepsilon$ at $\varepsilon =0 $ exists and
    \[
    \frac{d}{d \varepsilon} \norm{R(z) + \varepsilon z^j}_{L^1} \Bigg|_{\varepsilon=0} = \beta_j(R).
    \]
\end{restatable}

\begin{proof}
    Fix $0\le j\le n$ and define
    \[
        F(\varepsilon) = \norm{R(z)+\varepsilon z^j}_{L^1} = \frac{1}{2\pi}\int_0^{2\pi} |R(e^{it})+\varepsilon e^{ijt}|\,dt.
    \]
    We will prove $F'(0)=\beta_j(R)$. For $t\in[0,2\pi]$ such that $R(e^{it})\ne 0$, by Lemma \ref{lem:derivative_modulus}, differentiating
    the modulus yields
    \begin{align}\label{eq:pointwise_derivative}
        \left. \frac{d}{d\varepsilon} |R(e^{it})+\varepsilon e^{ijt}| \right|_{\varepsilon=0}
        = \Re\left( e^{ijt} \frac{\overline{R(e^{it})}}{|R(e^{it})|} \right).
    \end{align}
    By the reverse triangle inequality,
    \[
        |\varepsilon| = |R(e^{it})+\varepsilon e^{ijt}-R(e^{it})| \ge \Big||R(e^{it})+\varepsilon e^{ijt}| -|R(e^{it})|\Big|.
    \]
    For $\varepsilon\ne 0$, dividing by $|\varepsilon|$,
    \[
        1 \ge \left| \frac{|R(e^{it})+\varepsilon e^{ijt}| -|R(e^{it})|}{\varepsilon} \right| := |g_\varepsilon(t)|.
    \]

    For $t\in[0,2\pi]$ with $R(e^{it})\ne 0$, by \eqref{eq:pointwise_derivative},
    \[
        \lim_{\varepsilon\to 0}g_\varepsilon(t) = \Re\left( e^{ijt} \frac{\overline{R(e^{it})}}{|R(e^{it})|} \right).
    \]
    Since $R$ is a nonzero polynomial, it has only finitely many zeros on $\T$, so this limit holds almost everywhere on $[0,2\pi]$. By dominated convergence (applied along an arbitrary sequence $\varepsilon_k \to 0, \varepsilon_k \ne 0$),
    \[
    F'(0) = \lim_{\varepsilon\to 0} \frac{1}{2\pi}\int_0^{2\pi} \frac{|R(e^{it})+\varepsilon e^{ijt}| -|R(e^{it})|}{\varepsilon}\,dt
    = \frac{1}{2\pi}\int_0^{2\pi} \Re\left( e^{ijt} \frac{\overline{R(e^{it})}}{|R(e^{it})|} \right)\,dt = \Re\beta_j(R) = \beta_j(R),
    \]
    where the last equality follows from  $\beta_j(R)\in\R$.
\end{proof}

\section{Auxiliary lemmas}
\begin{lemma}\label{lem:composition_analytic}
    Let $F_1, F_2$ be analytic near 0, and suppose the coefficients of their Taylor expansion agree until degree $d$,
    \begin{align}\label{eq:composition_analytic_hypothesis}
        F_1(z) = \sum_{j=0}^d \alpha_j z^j + \sum_{j \ge d+1} \delta_j z^j, \qquad F_2(z) = \sum_{j=0}^d \alpha_j z^j + \sum_{j \ge d+1} \tilde{\delta}_j z^j.
    \end{align}
    Suppose further that $\psi$ is analytic near $\alpha_0 = F_1(0) = F_2(0)$. Then the Taylor coefficients of $\psi \circ F_1$ and $\psi \circ F_2$ agree until degree $d$.
\end{lemma}
\begin{proof}
    $\psi$ is analytic near $\alpha_0 = F_1(0)=F_2(0)$, so expanding,
    \[
    \psi(w) = \sum_{n=0}^\infty c_n (w-\alpha_0)^n.
    \]
    This series converges in some disc $|w-\alpha_0| < r_*$. Then,
    \[
    \psi(F_1(z)) - \psi(F_2(z))
    = \sum_{n=0}^\infty c_n \bigl((F_1(z) - \alpha_0)^n - (F_2(z) - \alpha_0)^n\bigr).
    \]
    Using the identity $x^n - y^n = (x-y) \sum_{j=0}^{n-1} x^{n-1-j}y^j$,
    \[
    (F_1(z) - \alpha_0)^n - (F_2(z) - \alpha_0)^n = (F_1(z) - F_2(z)) \sum_{j=0}^{n-1} (F_1(z) - \alpha_0)^{n-1-j} (F_2(z) - \alpha_0)^j.
    \]
    Define
    \[
    A(z) = \sum_{n=0}^\infty c_n \sum_{j=0}^{n-1}(F_1(z) - \alpha_0)^{n-1-j} (F_2(z) - \alpha_0)^j.
    \]
    Then, 
    \begin{align}\label{eq:psi_F1_F2}
        \psi(F_1(z)) - \psi(F_2(z)) = (F_1(z) - F_2(z))A(z).
    \end{align}

    We claim $A(z)$ is analytic near 0.
    Choose $\rho$ such that $0 < \rho <r_*$. For $z $ sufficiently close to 0, $|F_1(z) - \alpha_0|, |F_2(z) - \alpha_0| \le \rho$, and therefore,
    \[
    |A(z)| \le \sum_{n=0}^\infty |c_n| \sum_{j=0}^{n-1} \rho^{n-1} = \sum_{n=0}^\infty n |c_n| \rho^{n-1} < \infty.
    \]
    Hence, by the Weierstrass $M$-test (the bound holds termwise), the series defining $A$ converges uniformly for $z$ near $0$, and $A$ is analytic near $0$ as a uniform limit of analytic functions.
    
    By hypothesis \eqref{eq:composition_analytic_hypothesis}, 
    \[
    F_1(z) - F_2(z) = \sum_{j \ge d+1} (\delta_j - \tilde{\delta}_j)z^j = z^{d+1} C(z),
    \]
    where $C(z)$ is analytic near 0 because $F_1(z), F_2(z)$ are both analytic near 0. Therefore, by \eqref{eq:psi_F1_F2},
    \[
    \psi(F_1(z)) - \psi(F_2(z)) = z^{d+1} C(z) A(z).
    \]
    Since $C(z) A(z)$ is analytic near 0, it follows that we can write
    \[
    \psi(F_1(z)) - \psi(F_2(z)) = \sum_{j \ge d+1} \omega_j z^j,
    \]
    which concludes the proof.
\end{proof}

\begin{lemma}
\label{lem:matrix_equality}
Let $A,B\in\C^{(d+1)\times(d+1)}$ be lower triangular matrices. Suppose that
\[
A_{ij}>0, \qquad |B_{ij}|\le A_{ij}, \qquad 0\le j\le i\le d.
\]
If
\[
\norm{A}=\norm{B},
\]
then
\[
|B_{ij}|=A_{ij} \qquad (0\le j\le i\le d).
\]
\end{lemma}

\begin{proof}
Choose a unit vector $x\in\C^{d+1}$ such that
\[
\norm{Bx}_{\ell^2}=\norm{B}.
\]
Define $y\in\R^{d+1}$ by $y_j=|x_j|$. Then $y_j\ge0$ and $\norm{y}_{\ell^2}=1$.

For $0\le i\le d$, by definition of matrix multiplication and by the triangle inequality,
\begin{equation}\label{eq:mat_mult_triangle_ineq}
    |(Bx)_i| =\left|\sum_{j=0}^i B_{ij}x_j\right| \le\sum_{j=0}^i |B_{ij}|y_j \le\sum_{j=0}^i A_{ij}y_j =(Ay)_i.
\end{equation}
This implies
\begin{equation}\label{eq:b_norm_a_norm}
 \norm{B} = \norm{Bx}_{\ell^2} \le\norm{Ay}_{\ell^2} \le \norm{A}.   
\end{equation}
Since $\norm{A}=\norm{B}$ by hypothesis, equality is attained in all of the inequalities, and therefore
\[
\norm{Ay}_{\ell^2}=\norm{A}.
\]
By the spectral theorem, 
\begin{equation}\label{eq:eigenvenctor_eq}
    A^*Ay=\norm{A}^2y,
\end{equation}
where $A^*$ denotes the conjugate transpose of $A$.

We claim that $y_j>0$ for every $j$. To see this, first, for any $0\le i,j\le d$, 
\begin{equation}\label{eq:conjugate_transpose_positivity}
    (A^*A)_{ij} =\sum_{k=0}^d \overline{A_{ki}}A_{kj} \ge A_{di}A_{dj}>0,
\end{equation}
since $A$ is lower triangular and all its entries on and below the diagonal are strictly positive. Now suppose for contradiction that $y_i=0$ for some $i$.
Then the $i$-th coordinate of \eqref{eq:eigenvenctor_eq} would be
\begin{equation}\label{eq:matrix_contradiction}
    0=\norm{A}^2y_i = (A^* Ay)_i = \sum_{j=0}^d (A^*A)_{ij}y_j.
\end{equation}
However, every entry of $A^*A$ is strictly positive by \eqref{eq:conjugate_transpose_positivity},  $y_j\ge 0$ for all $0 \le j \le d$, and at least one $j$ satisfies $y_j>0$ because $\norm{y}_{\ell^2}=1$. This implies that the right-hand side of \eqref{eq:matrix_contradiction} is strictly positive which is a contradiction.

By \eqref{eq:b_norm_a_norm}, $\norm{Bx}_{\ell^2}=\norm{Ay}_{\ell^2}$, so equality
must hold in every coordinate of \eqref{eq:mat_mult_triangle_ineq} and thus $|(Bx)_i|=(Ay)_i$.
Therefore, the middle inequalities of \eqref{eq:mat_mult_triangle_ineq} must also be equalities,  and therefore,
\[
\sum_{j=0}^i (A_{ij}-|B_{ij}|)y_j=0.
\]
Since $A_{ij}-|B_{ij}|\ge0$ by hypothesis and $y_j>0$ for every $j$, each component in the sum must vanish. Therefore,
\[
|B_{ij}|=A_{ij} \qquad (0\le j\le i\le d).
\]
\end{proof}

A direct computation shows:
\begin{lemma}\label{lem:average_modulus}
    For $a, b \in \C$,
    \[
    \frac{1}{2\pi} \int_0^{2\pi} |a  + e^{i\theta} \overline{b}| \, d\theta \ge \frac{2}{\pi} (|a| + |b|).
    \]
    Equality holds if and only if $|a|=|b|$.
\end{lemma}

\begin{lemma}\label{lem:sign_change_rigidity}
Let $T$ be a real-valued continuous function on $\T$, and let $g \in L^{\infty}(\T)$ be real-valued and satisfy $\norm{g}_{L^{\infty}} \le 1$. 
Suppose
\begin{equation}\label{eq:sign_change_hypothesis}
    \frac1{2\pi}\int_0^{2\pi}T(t)g(t)\,dt =\norm{T}_{L^1}.
\end{equation}
Then
\[
T(t)g(t)=|T(t)| \qquad\text{a.e}.
\]
Furthermore, suppose there exists $\delta>0$ such that
\[
g(t)=1 \quad\text{for a.e. }t\in(t_0-\delta,t_0),
\]
and
\[
g(t)=-1 \quad\text{for a.e. }t\in(t_0,t_0+\delta),
\]
or vice versa. Then $T(t_0)=0$.

\end{lemma}

\begin{proof}
That is immediate.
\end{proof}

\begin{lemma}\label{lem:derivative_modulus}
    For $u, v \in \C$, $\varepsilon \in \R$, if $u + \varepsilon v \ne 0$,
    \[
    \frac{d}{d\varepsilon}|u + \varepsilon v| = \frac{\Re(v \overline{u}) + \varepsilon |v|^2}{|u  + \varepsilon v|}.
    \]
\end{lemma}
\begin{proof}
    Since $|u+\varepsilon v|^2 = |u|^2 + 2 \varepsilon \Re(v \overline{u}) + \varepsilon^2 |v|^2$,
    \[
    |u + \varepsilon v| = \sqrt{|u|^2 + 2 \varepsilon \Re (v \overline{u}) + \varepsilon^2 |v|^2},
    \]
    and differentiating,
    \[
    \frac{d}{d\varepsilon} |u + \varepsilon v| = \frac{\Re (v \overline{u}) + \varepsilon |v|^2}{|u + \varepsilon v|}.
    \]
\end{proof}
\bibliographystyle{amsplain}
\bibliography{references}

\end{document}